\documentclass[suppldata]{interact}

\usepackage{epstopdf}
\usepackage[caption=false]{subfig}
\usepackage{hyperref}
\usepackage[numbers,sort&compress]{natbib}
\bibpunct[, ]{[}{]}{,}{n}{,}{,}
\makeatletter
\def\NAT@def@citea{\def\@citea{\NAT@separator}}
\makeatother

\theoremstyle{plain}
\newtheorem{theorem}{Theorem}[section]
\newtheorem{lemma}[theorem]{Lemma}
\newtheorem{corollary}[theorem]{Corollary}

\theoremstyle{definition}

\theoremstyle{remark}

\renewcommand{\abstractname}{Abstract}
\renewcommand{\proofname}{Proof}

\begin{document}

\title{Sphere Dimensions and Multiplicities in Truncated Quillen Complexes of Finite $2$-Groups with $\Phi(P)=P'\cong C_4\times C_2$}

\author{
\name{Rui Gao\thanks{CONTACT Rui Gao. Email: ruigao131@hotmail.com} \thanks{Supported by National Natural Science Foundation of China (No. 12501022). Hubei Key Laboratory of Applied Mathematics. } and Anming Ni}
\affil{School of Mathematics and Statistics, Hubei University, Wuhan, P.R. China}
}

\maketitle

\begin{abstract}
Let $P$ be a group of order $2^n$ with $\Phi(P)=P'\cong C_4\times C_2$, and let $X(P)$ be the order complex of the poset of elementary abelian subgroups of $P$ of rank at least two. We first classify the capable $2$-groups $H$ satisfying $\Phi(H)=H'=Z(H)\cong C_2\times C_2$.
Up to isomorphism, four have order $32$, four have order $64$, and one has order $128$. If $Z(P)$ is cyclic, then $P/Z(P)\cong H\times E$, where $E$ is elementary abelian and exactly three of these nine groups can
occur as $H$. We classify the groups $P$ with cyclic center and give explicit presentations for each isomorphism class. There are $7$, $14$, and $17$
classes for $n=6,7,8$, respectively, and $18$ for each $n\geq9$. Without any restriction on the center, we determine the homotopy type of $X(P)$. It is either contractible or homotopy equivalent to a wedge
of spheres, each of dimension $m$ or $m+1$, where
$m=\lfloor n/2\rfloor-3$. This answers a question of Bouc and Th\'evenaz for this family.
We compute the number of spheres in each dimension and identify all groups for which both dimensions occur. There are exactly two such isomorphism classes for $n=7$, four for each odd $n\geq9$, and none for even $n$.
\end{abstract}

\begin{keywords}
finite $2$-groups; central quotients; elementary abelian subgroups; truncated Quillen complexes; wedges of spheres
\end{keywords}

\section{Introduction}\label{intro}
Let $p$ be a prime and $P$ a nontrivial finite $p$-group. The Quillen poset $\mathcal A_p(P)$ consists of the nontrivial elementary abelian
subgroups of $P$, ordered by inclusion. Quillen~\cite[Lemma~2.2]{Quillen} proved that its order complex $|\mathcal A_p(P)|$ is contractible.
The truncated Quillen complex $X(P)=|\mathcal A_p(P)_{\geq 2}|$, the full subcomplex spanned by the subgroups of rank at least two, need not be contractible.

Bouc and Th\'evenaz~\cite[Theorem~14.1,
Question~14.3 and Example~14.4]{BT} proved that $X(P)$ has the homotopy type of a wedge of spheres. They asked whether all the spheres have the same dimension for odd $p$ and whether their
dimensions differ by at most one for $p=2$. They exhibited a group $P$ of order $64$ with $|Z(P)|=2$ and $\Phi(P)=P'\cong C_4$ for which
$$X(P)\simeq \left(\bigvee^{2} S^0\right)\vee
\left(\bigvee^{4} S^1\right).$$

Bornand~\cite[Corollary~4.12]{Bo2} answered both questions affirmatively when the derived subgroup $P'$ is cyclic. Fumagalli and Shareshian~\cite[p.~773]{FJ} showed that for every nonnegative integer $m$ there exist an odd
prime $p$ and a finite $p$-group $P$ such that $X(P)$ has nonzero reduced homology in exactly $m$ degrees. Since the multiplicity of $S^i$ in the wedge is the $i$th reduced Betti number of $X(P)$, this gives a negative answer to the first question in general.

For odd $p$, Xu~\cite{XuX} proved that all the spheres have the same dimension if $P'$ is elementary abelian of rank two. Gao, Liu and Xu~\cite[Theorem~1.2 and Remark~2]{Gao}
extended this result to $p=2$ and asked whether at most two consecutive dimensions occur whenever
$P'\cong C_{p^m}\times C_{p^n}$ with $m,n\geq 1$.

Fu, Gao and Zhao~\cite[Corollary~4.5 and Remark~1]{Gaofu} subsequently proved that $X(P)$ is contractible whenever $P'$ is isomorphic to the Klein four-group. They also drew attention to
the problem of expressing the reduced Betti numbers of $X(P)$ in terms of the structure of an arbitrary finite $2$-group $P$.

The smallest abelian $2$-group of rank two with distinct invariant factors is $C_4\times C_2$. As in the example of order $64$, we assume that the Frattini subgroup $\Phi(P)$ coincides with $P'$.

\smallskip
\noindent\textbf{Question.}
\emph{Let $P$ be a finite $2$-group with $\Phi(P)=P'\cong C_4\times C_2$. When is $X(P)$ contractible? Otherwise, in which dimensions do spheres occur, and with what multiplicities?}

Since $X(P)$ is contractible whenever $Z(P)$ is noncyclic, it suffices to consider groups with cyclic center. In Section~\ref{sec:3} we classify the finite $2$-groups with cyclic center and $\Phi(P)=P'\cong C_4\times C_2$.
The homotopy types computed in Section~4 yield the following answer to the question of Bouc and Th\'evenaz.

\begin{theorem}\label{A}
Up to isomorphism, there are exactly nine capable $2$-groups $H$ satisfying $\Phi(H)=H'=Z(H)\cong C_2\times C_2$. Four have order $32$, four have order $64$, and one has order $128$.

Let $P$ be a group of order $2^n$ with $\Phi(P)=P'\cong C_4\times C_2$. Then $P/Z(P)\cong G\times C_2^r$ for some $r\geq0$, where $G$ is capable and $\Phi(G)=G'=Z(G)$ is isomorphic to $C_2$ or $C_2\times C_2$. In the first case $G\cong D_8$. In the second, exactly three of the nine groups classified in Theorem~\ref{capable}
occur as $G$, namely
$$
\operatorname{SmallGroup}(32,27),\qquad
\operatorname{SmallGroup}(32,28),\qquad
\operatorname{SmallGroup}(64,226).$$
If $Z(P)$ is cyclic, then $G\not\cong D_8$, $|Z(P)|\in\{2,4\}$ and $n\geq6$. In this case the numbers of isomorphism classes of $P$ are $7$, $14$ and $17$ for $n=6,7,8$, respectively, and $18$ for each $n\geq9$.
\end{theorem}

In Section~\ref{sec:4} we compute the multiplicities for the groups in Theorems~\ref{thm:center-c2}--\ref{the64c4}. Theorems~\ref{the3227c2p}--\ref{the64c4p} and Corollary~\ref{cor4}
answer the question of Bouc and Th\'evenaz.

\begin{theorem}\label{B}
Let $P$ be a group of order $2^n$ with $\Phi(P)=P'\cong C_4\times C_2$, and put $m=\lfloor n/2\rfloor-3$. Then $X(P)$ is either contractible or homotopy equivalent to a wedge of spheres, each of dimension $m$ or $m+1$. Both dimensions occur if and only if $n=2m+7$ and $P$
belongs to one of the following classes in Theorem~\ref{the64c2}. For $m=0$ these are (ii) and (vi), and for $m\geq1$ they are (ii), (iv), (v) and (vi). In each such case $Z(P)\cong C_2$ and $P/Z(P)\cong D_8\times D_8\times C_2^{2m}$.
\end{theorem}

For $n=2k+7$, case (ii) of Theorem~\ref{the64c2} gives
$P=SD_{16}*D_{16}*D_8^{*k}$, where $SD_{16}$ is semidihedral of
order $16$. We identify the central involutions and omit the last
factor for $k=0$. For every $k\geq0$, the multiplicities of $S^k$
and $S^{k+1}$ in $X(P)$ are $N(2^{k+2}-3)$ and $N(2^{k+2}+1)$,
respectively, where $N=2^{(k+1)^2}$.

\section{Preliminaries}
\label{sec:2}

In this section, we fix some notation and recall several commutator identities and topological results used throughout the paper.

Let $P$ be a finite $p$-group. We use $c(P)$, $d(P)$, and $\exp(P)$ to denote the nilpotency class, the minimal number of generators, and the exponent of $P$, respectively. For $k\geq1$, we denote by $C_{p^k}$ the cyclic $p$-group of order $p^k$, and $C^{(t)}_{p^k}$ the direct product of $t$ copies of the cyclic group of order $p^k$. For any nonnegative integer $s$, we define
$$\Omega_s(P)=\langle a\in P\mid a^{p^s}=1\rangle,\quad\mho_s(P)=\langle a^{p^s}\mid a\in P\rangle.$$
The Frattini subgroup $\Phi(P)$ of $P$ is equal to $P'\mho_1(P)$. The rank of $P$ is the integer $\text{rk}(P)$ defined as the dimension of $P/\Phi(P)$ as a vector space over $\mathbb{F}_p$. Recall that a $p$-group $G$ is extraspecial if and only if $Z(G)=G'=\Phi(G)\cong C_p$.

Let $H$ and $K$ be subgroups of a group $G$.
If $G=HK$ and $[H,K]=1$, then $G$ is called the
central product of $H$ and $K$, denoted by $G=H*K$.
In this case, $H\cap K\leq Z(G)$.

Unless otherwise stated, all central products of $2$-groups in this paper are taken over a common central subgroup of order two. For $\ell\geq1$, we denote by $G^{*\ell}$ the central product of $\ell$ copies of $G$ with the specified central involutions identified. In particular, $G^{*1}=G$. By convention, a factor $G^{*0}$ is omitted.

The lower and upper central series of $P$ are
\begin{gather*}
P=P_1>P_2>\cdots>P_{c+1}=1,\\
1=Z_0(P)<Z_1(P)<\cdots<Z_c(P)=P.
\end{gather*}

Next, we give some formulae for commutator calculations.

\begin{lemma}\label{lem2.1}\cite[Lemma 1.4]{C}
Let $x$, $y$, and $z$ be elements of a group $G$.

(i) $xy=yx[x,y]$.

(ii) $x^y=x[x,y]$.

(iii)$[x,y]=[y,x]^{-1}$.

(iv)$[x,y]^z=[x^z,y^z]$.

(v)$[xy,z]=[x,z]^y[y,z]=[x,z][x,z,y][y,z]$.

(vi) $[x,yz]=[x,z][x,y]^{z}=[x,z][x,y][x,y,z]$.

(vii) $[x,y^{-1}]=([x,y]^{y^{-1}})^{-1}$.

(viii) $[x^{-1},y]=([x,y]^{x^{-1}})^{-1}$.
\end{lemma}

\begin{lemma}\label{lem2.2}\cite{XuM1}
Let $G$ be a metabelian group and $a, b, c$ the elements of $G$. Then

(i) $[a, b, c][b, c, a][c, a, b]=1$.

(ii) For any positive integers $m$ and $n$,
$$
[a^m, b^n]=\prod_{i=1}^m\prod_{j=1}^n[ia, jb]^{\binom{m}{i}\binom{n}{j}},$$
where $[ia, jb]=[a, b, \underbrace{a,\cdots, a}_{i-1}, \underbrace{b,\cdots, b}_{j-1}]$.
\end{lemma}

Two subgroups $A,B\in\mathcal A_p(P)_{\geq2}$ have a common upper bound in this poset if and only if $[A,B]=1$. In that case $AB$ is their least upper bound. Quillen's criterion below shows how such upper bounds can be used to contract $X(P)$.

A poset $\mathcal X$ is \emph{contractible} if its order complex $|\mathcal X|$ is homotopy equivalent to a point, or equivalently, if the identity map on $|\mathcal X|$ is homotopic to a constant map. Following Quillen \cite[p.~103]{Quillen}, we call $\mathcal X$ \emph{conically contractible} if there exist $x_0\in\mathcal X$ and an order-preserving map
$f\colon\mathcal X\to\mathcal X$ such that
$$
x\leq f(x)\geq x_0 \qquad (x\in\mathcal X).
$$
By Quillen's homotopy property, these inequalities yield
$\operatorname{id}_{|\mathcal X|}\simeq |f|\simeq c_{x_0}$, where $c_{x_0}$ is the constant map with value $x_0$.

If a finite $p$-group $P$ has noncyclic center, then
$E=\Omega_1(Z(P))$ belongs to $\mathcal A_p(P)_{\geq2}$.
Since $E$ is central, $A\mapsto AE$ is an order-preserving
self-map of this poset. The inclusions $A\leq AE\geq E$ give a contraction of $X(P)$ to the vertex $E$. Thus it suffices to consider groups with cyclic center.

We refer the reader to \cite{Be,G} for background on finite group theory and to \cite{Ha} for background on algebraic topology..

\begin{lemma}\label{lem:gluing}\cite[Lemma~1]{Ku1998}.
Let $X_1,\ldots,X_m$ be subcomplexes of a simplicial complex $X$, where $m\geq 2$, such that
$$X=\bigcup_{i=1}^{m}X_i.$$
Suppose that
$$X_{i_1}\cap\cdots\cap X_{i_k}$$
is contractible whenever $2\leq k\leq m$ and $1\leq i_1<\cdots<i_k\leq m$. Then
$$X\simeq\bigvee_{i=1}^{m}X_i.$$
In particular, if $X=X_1\cup X_2$ and both $X_2$ and $X_1\cap X_2$ are contractible, then $X\simeq X_1$.
\end{lemma}

\section{The structure of Certain Classes of Finite $2$-Groups}
\label{sec:3}

\begin{lemma}\label{P^2}
Let $P$ be a finite $2$-group, and if $\Phi(P)=P'$, then $\mho_1(P)=P'$.
\end{lemma}

\begin{proof}
Clearly $P/\mho_1(P)$ is an elementary abelian $2$-group, so $P'\le \mho_1(P)$. Also for $P$, we have $\Phi(P)=\mho_1(P)P'$, and since $\Phi(P)=P'$, we get $\mho_1(P)\le P'$. Therefore $\mho_1(P)=P'$.
\end{proof}

\begin{lemma}\label{cP}
Let $P$ be a finite $2$-group, and if $\Phi(P)=P'\cong C_4 \times C_2$, then $\exp(P_3)=2$ and $c(P)=3$.
\end{lemma}

\begin{proof}
If $c(P)=2$, then $P'\le Z(P)$. Then for any $x,y\in P$, since $x^2\in\mho_1(P)=P'\le Z(P)$, we have$$[x,y]^2=[x^2,y]=1.$$
Thus $P'$ must be an elementary abelian $2$-group, contradicting $P'\cong C_4\times C_2$. Hence $c(P)\ge 3$.
	
Consider the generators of $P_3$. Assume there exist $x \in P$ and $y \in P'$ such that $c = [x,y]$ has order $4$. Since $x^2\in\mho_1(P)=P'$ and $[x^2,y]=1$, we have $x c x^{-1} = c^{-1}$. From $xy = yxc$ we get $x y x^{-1} = y c^{-1}$, hence $|y| = |yc^{-1}|$. Also $y \in P'$, so $y$ commutes with $c$. If $|y|=2$, then $|yc^{-1}|=4$, a contradiction; if $|y|=4$, then $y^2 = c^2$, since $(P')^2$ is of order two and $P'$ is abelian, so $(yc^{-1})^2=y^2 c^{-2}=1$, hence $|yc^{-1}|=2$, a contradiction. Therefore $\exp(P_3)=2$.
	
Furthermore, for any $x \in P$ and $y \in P'$, we have $x c x^{-1} = c^{-1} = c$, so $x$ commutes with $c$. If c $\notin$ Z(P), there exists $g\in P$ such that $[c,g]\neq 1$. Put $d=[g,y]$. Similarly, we have $[d,g]=1$. Since $\mho_1(P')$ is a characteristic subgroup of $P$ of order two, $\mho_1(P')\leq Z(P)$. Thus $c\notin\mho_1(P')$. As $c^2=1$ and
$P'\cong C_4\times C_2$, we obtain $\Omega_1(P')=\langle c\rangle\times\mho_1(P')$. Since $[c,x]=1$, it follows that $x$ centralizes $\Omega_1(P')$. In particular, $[d,x]=1$, as $d\in P_3\leq\Omega_1(P')$. Consequently, $1=[gx,y,gx]=[c,g]^x\neq 1$, a contradiction. Hence $c\in Z(P)$. Thus $P_3 = \langle [x,y] \mid x \in P, y \in P' \rangle \le Z(P)$, so $\gamma_4(P)=1$. Combined with $c(P)\ge 3$, we get that the nilpotency class of $P$ is $3$.
\end{proof}

\begin{lemma}\label{expP}
Let $P$ be a finite $2$-group such that $\Phi(P)=P'\cong C_4 \times C_2$, then $\exp(P)=8$.
\end{lemma}

\begin{proof}
Clearly, $\exp(P)\ge 4$. For any $g\in P$, since $g^2\in P'$, and the exponent of $P'\cong C_4\times C_2$ is $4$, we have $g^8=(g^2)^4=1$, hence $\exp(P)\le 8$. If $\exp(P)=4$, since $\mho_1(P)=P'$ is abelian, then $P'$ is elementary abelian, contradicting $P'\cong C_4\times C_2$. Then $\exp(P)=8$.
\end{proof}

\begin{lemma}\label{lemdercapcen}
Let $P$ be a finite $2$-group with $P'\cong C_4\times C_2$. Then

(1) If $P'\cap Z(P) \cong C_4$ and $P/C_P(P')\cong C_2$, then $P'\lneq\Phi(P)$.

(2) If $P'\cap Z(P) \cong C_2\times C_2$ and $P/C_P(P')\cong C_2\times C_2$, then $P'\lneq\Phi(P)$.
\end{lemma}

\begin{proof}
Write $P'=\langle a\rangle \times \langle b\rangle$, where $|a|=4$, $|b|=2$. For convenience, set $C=C_P(P')$. We argue by contradiction and assume $P'=\Phi(P)$.

For any $x,y\in C$, since $x^2\in\Phi(P)=P'$ and $y$ commutes with $P'$, we have
$$[x,y]^2=[x^2,y]=1.$$
Hence every element of $C'$ has order at most $2$, and $C'\le\Omega_1(P')=\langle a^2,b\rangle$.

Since $C'~\text{char}~C\lhd P$, we have $C'\lhd P$. For any $g\in P$, consider the commutator $[u,v]$ with $u,v\in C$. Since $u^{-1}u^g=[u,g]\in P'\leq Z(C)$, we get $[u,v]^g=[u^g,v^g]=[u,v]$; hence the conjugation action of $g$ on $C'$ fixes every element of $C'$. We now treat cases (1) and (2) separately.

(1)Since $P'\cap Z(P) \cong C_4$, replacing $a$ by $ab$ if necessary, we may assume that $P'\cap Z(P)=\langle a\rangle$. By Lemma~\ref{cP} we have $P_3 = \langle a^2 \rangle$. Let $h\in P\setminus C$. Then $[b,h]=a^2$, i.e. $b^h=a^2b$. But since $h$ fixes every element of $C'$ under conjugation, we have $b\notin C'$, so $C'\le\langle a^2\rangle$. Moreover, for any $x\in C$, we have $[x,h^2]=1$, so $[x,h]^h=[x,h]^{-1}$. Write $[x,h]=a^ib^j\in P'$, where $i=0,1,2,3$; $j=0,1$. Then $(a^h)^i(b^h)^j=a^{-i}b^{-j}$, i.e. $a^i(a^2b)^j=a^{-i}b^{-j}$, which gives $i+j\equiv0\pmod 2$, hence $[x,h]\in\{1,a^2,ab,a^3b\}$. Thus $\langle [h,x]\mid x\in C\rangle\leq\langle ab\rangle$.

Since $P/C\cong C_2$, we have $P=C\cup hC$ and $P=\langle h\rangle C$. Hence
$$P'=C'\langle [h,x]\mid x\in C\rangle\leq\langle ab\rangle\cong C_4,$$
contradicting $P'\cong C_4\times C_2$. Therefore $P'\lneq\Phi(P)$.

(2) Since $P/C\cong C_2\times C_2$, there exist $x,y\in P\setminus C$ such that $x^2\in C$, $y^2\in C$, and $P=\langle x,y\rangle C$. Since $P'\cap Z(P)=\langle a^2,b \rangle$ and $x\notin C$, we have $[a,x]\in\{a^2,b,a^2b\}$, and similarly $[a,y]\in\{a^2,b,a^2b\}$. Since $[a,P]\leq\langle a^2,b\rangle\leq Z(P)$, the map $g\mapsto[a,g]$ is a homomorphism from $P$ to $\langle a^2,b\rangle$ with kernel $C_P(a)=C$, as $b\in Z(P)$.
Since $|P:C|=|\langle a^2,b\rangle|=4$, we obtain $P/C\cong\langle a^2,b\rangle$. Hence we may choose $xC$ and $yC$ to be the preimages of $a^2$ and $b$, respectively, so that $[a,x]=a^2$ and $[a,y]=b$. Thus $a^x=a^3$, $a^y=ab$, and $a^{xy}=a^3b$.

For any $z\in C$, we have $[z,y^2]=1$, so $[z,y]^y=[z,y]^{-1}$. Write $[z,y]=a^ib^j\in P'$, where $i=0,1,2,3$; $j=0,1$. Then $(a^y)^i(b^y)^j=a^{-i}b^{-j}$, i.e. $(ab)^i b^j=a^{-i}b^{-j}$, which gives $i\equiv0\pmod 2$. Hence $[z,y]\in\langle a^2,b \rangle$. Similarly, $[z,xy]\in\langle a^2,b \rangle$. Since $[z,xy]=[z,y][z,x]^y$, we get $[z,x]\in\langle a^2,b \rangle$. Consequently,
$$\langle [x,z],[y,z]\mid z\in C\rangle\leq\langle a^2,b \rangle.$$

Since $P=\langle x,y\rangle C$, we have
$$P'=C'\langle [x,y],[x,z],[y,z]\mid z\in C\rangle.$$
Thus $[x,y]\notin\langle a^2,b \rangle$, otherwise $P'\leq\langle a^2,b \rangle$, contradicting $P'\cong C_4\times C_2$. Write $[x,y]=a^ib^j$; then $i$ must be odd. Consider $[x,y^2]$. On the one hand,
$$[x,y^2]=[x,y][x,y]^y = a^ib^j(a^ib^j)^y=a^ib^j(ab)^ib^j=a^{2i}b^i=a^2b^i.$$
On the other hand, since $y^2 \in P'$, write $y^2=a^kb^l$. Also $b\in Z(P)$ and $a^x=a^3$, so
$$[x,y^2]=[x, a^kb^l]=[x,a^k]= a^{2k}.$$
Comparing the two expressions gives $a^2b^i=a^{2k}$, hence $i$ is even, contradicting the fact that $i$ is odd. Therefore $P'\lneq\Phi(P)$.
\end{proof}

\begin{lemma}\label{dercapcen}
Let $P$ be a finite $2$-group such that $\Phi(P)=P'\cong C_4 \times C_2$. Then $P' \cap Z(P) \cong C_2$ or $C_2\times C_2$. More precisely, if $P/C_P(P')\cong C_2$, then $P' \cap Z(P) \cong C_2\times C_2$; if $P/C_P(P')\cong C_2\times C_2$, then $P' \cap Z(P) \cong C_2$.
\end{lemma}

\begin{proof}
Write $P'=\langle a\rangle \times \langle b\rangle$, where $|a|=4$, $|b|=2$. It is easy to see that $\langle a^2\rangle$ is a characteristic subgroup of $P'$, and since $P'$ is normal in $P$, it follows that $\langle a^2\rangle$ is normal in $P$, and every $g\in P$ fixes $a^2$ under conjugation on $P'$. Hence $a^2\in Z(P)$, so $\langle a^2\rangle \le P'\cap Z(P)$.

For any $g\in P$, consider the conjugation action of $g$ on $P'$:
$$\alpha_g: P'\to P', \quad \alpha_g(x)=g^{-1}xg.$$
Since $\mho_1(P)=P'$, we have $g^2\in P'$, and because $P'$ is abelian, $\alpha_g^2=\alpha_{g^2}=\operatorname{id}$; hence each $\alpha_g$ has order $1$ or $2$. Define the map
$$\varphi : P \to \operatorname{Aut}(P'), \quad \varphi(g)=\alpha_{g^{-1}}.$$
It is readily verified that $\varphi$ is a homomorphism, and $\operatorname{Ker}\varphi=C_P(P')$. Thus
$$P / C_P(P') \hookrightarrow \operatorname{Aut}(P').$$
If $P=C_P(P')$, then $P' \subseteq Z(P)$, so $P$ has nilpotency class $2$, contradicting Lemma~\ref{cP}. Hence $P\neq C_P(P')$, and so $P/C_P(P')$ is a nontrivial elementary abelian $2$-subgroup of $\operatorname{Aut}(P')$. A direct computation of $\operatorname{Aut}(P')$ shows that $P/C_P(P')$ is isomorphic to $C_2$ or $C_2\times C_2$. If $P/C_P(P')\cong C_2$, its fixed point subgroup on $P'$
is either $\langle a\rangle$, $\langle ab\rangle$ or
$\langle a^2,b\rangle$. Replacing $a$ by $ab$ if necessary, we may assume that it is either $\langle a\rangle$ or $\langle a^2,b\rangle$. If $P/C_P(P')\cong C_2\times C_2$, its fixed point subgroup on $P'$ is either
$\langle a^2\rangle$ or $\langle a^2,b\rangle$. Meanwhile,
$$C_{P'}(P / C_P(P')) = \{ x \in P' \mid \forall g \in P,\ g^{-1} x g = x \} = P' \cap Z(P).$$ By Lemma~\ref{lemdercapcen}, the claim follows.
\end{proof}

\begin{lemma}\label{center}
Let $P$ be a finite $2$-group such that $\Phi(P)=P'\cong C_4 \times C_2$. Then $\exp(Z(P))=2$ or $4$. In particular, if $Z(P)$ is cyclic, then $Z(P)\cong C_2$ or $C_4$.
\end{lemma}

\begin{proof}	
For any $z\in Z(P)$, since $\mho_1(P)=P'$, we have $z^2\in P'$, so $z^2\in P'\cap Z(P)$. By Lemma~\ref{dercapcen}, we have $P'\cap Z(P)\cong C_2$ or $C_2\times C_2$, hence $z^4=1$, which proves the claim.
\end{proof}

\begin{lemma}\label{lowcen}
Let $P$ be a finite $2$-group such that $\Phi(P)=P'\cong C_4 \times C_2=\langle a\rangle \times \langle b\rangle$, where $|a|=4$, $|b|=2$. Then the lower central series of $P$ is $P=P_1>P_2=P'>P_3=\langle a^2\rangle>P_4=1$.
\end{lemma}

\begin{proof}
Since $\Phi(P)=P'$, for all $x, y\in P$, we have $x^2\in P'$, then $[x^2,y]\in P_3$, thus $[x,y]^2=[x^2,y][x,y,x]^{-1}\in P_3$, we obtain $\langle a^2 \rangle=\mho_1(P')\le P_3$. By Lemmas~\ref{cP} and~\ref{dercapcen}, we know that $P_3=\langle a^2, b\rangle$ or $\langle a^2\rangle$.

If $P_3=\langle a^2, b\rangle$, then by Lemma~\ref{dercapcen} we have $P/C_P(P') \cong C_2$. Take $x\in P\setminus C_P(P')$. For any $g\in P'$, consider the map $\varphi:P'\to P_3$ given by $\varphi(g)=[g,x]$. It is easily checked that $\varphi$ is a homomorphism. Moreover, let $[h,y]\in P_3$ be an arbitrary commutator with $h\in P'$ and $y\in P$. If $y\in C_P(P')$, then $[h,y]=1$, which clearly has a preimage. If $y\notin C_P(P')$, since $P=C_P(P')\cup xC_P(P')$, we have $y=xz$ for some $z\in C_P(P')$. Then
$$[h, y]=[h, xz]=[h, z][h,x][h,x,z]=[h, x]=\varphi(h),$$
so $\varphi$ is surjective. Therefore
$$|P_3| = |P' : \ker\varphi| = |P' : C_{P'}(x)|.$$
But $C_{P'}(x)$ is the fixed point set of the conjugation action of $x$ on $P'$; a direct computation gives that $|C_{P'}(x)|=4$ in all cases. Hence $|P' : C_{P'}(x)|=2$, so $|P_3|=2$, a contradiction.

Thus $P_3=\langle a^2\rangle$, as required.
\end{proof}

Recall that a group $G$ is said to be capable if there exists some group $H$ such that $G\cong H/Z(H)$, which is a term coined by J.K. Senior and M. Hall, Jr., see \cite{Hal}. Beyl, Felgner, and Schmid characterize exactly which extraspecial $p$-groups and which metacyclic groups are capable.

\begin{lemma}\label{Beyl}\cite[Corollary 8.2]{Beyl}
An extraspecial $p$-group is capable if and only if it is either dihedral of order 8, or of order $p^3$ and exponent $p>2$.
\end{lemma}

\begin{lemma}\label{He}\cite[Proposition 3]{He}
If $G$ is a finite group such that
$$C_p \times C_p = G' \subseteq Z(G)$$
and $G$ is capable, then $p^2 < |G/Z(G)| < p^6$.
\end{lemma}

\begin{theorem}\label{capable}
Let $P$ be a capable $2$-group such that $\Phi(P)=P'=Z(P)\cong C_2\times C_2$. Then $P$ is one of the following groups: Smallgroup(32,27), Smallgroup(32,28), Smallgroup(32,31), Smallgroup(32,34), Smallgroup(64,216), Smallgroup(64,226), Smallgroup(64,236), Smallgroup(64,242), Smallgroup(128,2281).
\end{theorem}

\begin{proof}
Put $W=P'=Z(P)$ and $V=P/W$. Since $[x^2,y]=[x,y]^2=1$,
$V$ is elementary abelian. Write $d=\dim_{\mathbb F_2}V$. For finite $P$, Lemma~\ref{He} applies with $p=2$ and gives $2^2<|P/Z(P)|=2^d<2^6$. As $|W|=4$, the possibilities for $d$ are $3,4,5$, corresponding to
orders $32,64,128$, respectively. The argument below also establishes finiteness if it is not assumed at the outset.

Use additive notation for $V$ and $W$. Since $W$ is central of exponent two, the maps $q(xW)=x^2$ and $B(xW,yW)=[x,y]$ are well defined and $q(u+v)=q(u)+q(v)+B(u,v)$. The alternating bilinear map $B$ has zero radical since $W=Z(P)$, and its values span $W$ since $W=P'$. The square map $q$ determines the group up to isomorphism. Indeed, every element has a unique expression as an ordered product of distinct basis lifts followed by an element of $W$. Multiplication in this form requires only the squares and pairwise commutators of the lifts, all determined by $q$. Conversely, every group isomorphism induces linear isomorphisms on the corresponding quotient spaces and derived subgroups preserving the square maps.

We claim that there is a surjective linear map $\rho:V\to W$ such that
$$\rho(v)\ne0\quad\Longrightarrow\quad q(v)\in\{0,\rho(v)\}.$$
Choose an epimorphism $\pi:H_0\to P$ with kernel $Z(H_0)$. Let $a_1,a_2$ lift a basis $w_1,w_2$ of $W$. Since $[a_i,H_0]\leq Z(H_0)$, the homomorphism $t\mapsto[a_i,t]$ kills $H_0'Z(H_0)=\pi^{-1}(W)$.
Also $[a_i,t]^2=[a_i^2,t]=1$ since $a_i^2\in Z(H_0)$.
Thus we have linear maps
$$
A_i:V\to T,\qquad A_i(\pi(t)W)=[a_i,t],\qquad T=\Omega_1(Z(H_0)).
$$
Here $T$ consists of the elements of $Z(H_0)$ whose square is one. A relation $\alpha A_1+\beta A_2=0$ would give $a_1^\alpha a_2^\beta\in Z(H_0)$, hence $\alpha w_1+\beta w_2=0$. Thus $A_1,A_2$ are independent. For $v=\pi(t)W$, if $q(v)=\alpha w_1+\beta w_2$, then $t^2\in a_1^\alpha a_2^\beta Z(H_0)$. Since $[t^2,t]=1$, we get $\alpha A_1(v)+\beta A_2(v)=0$.

For each $\lambda\in T^*$, define $L_\lambda(v)=\lambda(A_2(v))w_1+\lambda(A_1(v))w_2$.
The coordinate determinant of $q(v)$ and $L_\lambda(v)$ equals $\lambda(\alpha A_1(v)+\beta A_2(v))=0$. Over $\mathbb F_2$ two dependent nonzero vectors are equal, so any surjective $L_\lambda$ will serve as $\rho$.

If all images lay in one line, their coordinates would satisfy a common nontrivial linear relation. Since $T^*$ separates points, this would contradict the independence of $A_1,A_2$. Hence, if no $L_\lambda$ is onto, two have rank one and distinct images. Their kernels coincide, for otherwise their sum would be onto and still of the form $L_\lambda$. Write $V_0$ for this common kernel and choose $x\notin V_0$. For $u\in V_0$, $q(x+u)$ lies in both image lines and is zero. Thus $q(u)=B(x,u)$ and $B(V_0,V_0)=0$. As $V=V_0\oplus\langle x\rangle$, all values of $B$ lie in $B(x,V_0)$, so $B(x,V_0)=W$. Now $\rho(u+tx)=B(x,u)$, $t\in\mathbb F_2$, has the required properties.

Put $U=\ker\rho$ and $w_3=w_1+w_2$. Choose $x_1,x_2$ with $\rho(x_i)=w_i$ and set $x_3=x_1+x_2$. For $u\in U$ and $i=1,2,3$, $q(u)+B(x_i,u)=q(x_i+u)+q(x_i)\in\langle w_i\rangle$.
Adding the left-hand side at $u,v,u+v\in U$ gives $B(u,v)\in\langle w_i\rangle$ for each $i$. Hence $B(U,U)=0$, so $q|_U$ is linear. Write
$$q(x_i)=\epsilon_iw_i,\qquad q(u)+B(x_i,u)=u_iw_i,$$
where each $u_i$ depends linearly on $u$. Summing the second identity over $i$ and using $x_1+x_2+x_3=0$ gives
$$q(u)=\sum_{i=1}^3u_iw_i,\qquad q(x_i+u)=(\epsilon_i+u_i)w_i,
\qquad B(x_i,u)=\sum_{j\ne i}u_jw_j.$$
If all three coordinates vanish, then $B(u,V)=0$, so $u=0$. Thus $u\mapsto(u_1,u_2,u_3)$ embeds $U$ in $\mathbb F_2^3$. This embedding is independent of the order bound and, since $V/U\cong W$,
also proves that $P$ is finite. For the three orders given by the lemma, $m=\dim U=d-2$ is $1,2,3$, respectively.

Write $110$ for $(1,1,0)$, and similarly for other vectors. Permuting the three nonzero elements of $W$ permutes the coordinates of both $U$ and $\epsilon=(\epsilon_1,\epsilon_2,\epsilon_3)$. Replacing $x_1,x_2$ by $x_1+s,x_2+t$, with $s,t\in U$, gives
$$\epsilon\longmapsto\epsilon+(s_1,t_2,s_3+t_3).$$
To distinguish the groups, use the invariant $n_0=|q^{-1}(0)|$. The zeros in $U$ form $U\cap\langle111\rangle$. Exactly half of $x_i+U$
consists of zeros if the $i$th coordinate function is nonzero. Otherwise the whole coset or none of it consists of zeros according as $\epsilon_i=0$ or $1$.

If $|P|=32$. Here $U=\langle u\rangle$, where, up to permutation, $u$ is $100$, $110$ or $111$. For $u=100$, take $\epsilon_1=0$. Since $B(x_1,u)=0$ and $B(x_2,u)=w_1$, the value $B(x_1,x_2)=\epsilon_2w_2+\epsilon_3w_3$ must lie outside $\langle w_1\rangle$. Thus $\epsilon_2\ne\epsilon_3$, and interchanging the last two coordinates if necessary gives $\epsilon=001$.
For $u=110$, the first two entries can be cleared independently. For $u=111$, we may add any vector $(a,b,a+b)$ to $\epsilon$. In either case $\epsilon$ reduces to $000$ or $001$.

The choices $(u,\epsilon)=(110,000)$ and $(111,000)$ are equivalent. In the former, make the change of basis
$$(x_1,x_2,u)\longmapsto(x_2,x_1,u+x_3).$$
The identities $q(u+x_3)=0$, $B(x_2,u+x_3)=w_1$ and $B(x_1,u+x_3)=w_2$ give the latter square map. For the four remaining representatives
$$(100,001),\quad(110,000),\quad(110,001),\quad(111,001),$$
the values of $n_0$ are $4,5,3,5$, respectively.
The second zero set contains the plane $\langle x_1,x_2\rangle$.
The fourth is $\{0,u,x_1,x_2,x_3+u\}$ and contains no plane, as the sum of any two distinct nonzero members lies outside it. Thus all four maps are inequivalent.

If $|P|=64$. Up to permutation, the plane $U$ has one of the equations
$$u_3=0,\qquad u_1=u_2,\qquad u_1+u_2+u_3=0.$$
In the first case the first two entries of $\epsilon$ can be cleared, leaving $000$ or $001$. In either of the other planes, first choose $t$ with $t_2=\epsilon_2$, then $s$ with $(s_1,s_3)=(\epsilon_1,\epsilon_3+t_3)$. This is possible since projection onto coordinates one and three is onto. Hence $\epsilon=000$ suffices in both cases. The four values of $n_0$ are $9,5,8,7$, respectively, so all four maps are inequivalent.

If $|P|=128$. Here $U=\mathbb F_2^3$ and all entries of $\epsilon$ can be cleared. There is at most one class. It remains to prove that all nine maps occur. Write $\epsilon=(0,0,\delta)$ in each case.
Form the central product $D=D_{16}*D_{16}*D_{16}$ of three dihedral groups of order $16$. Use rotations $r_i$ and reflections $s_i$ with
$$
|r_i|=8,\qquad s_i^2=1,\qquad s_ir_is_i^{-1}=r_i^{-1},\qquad
r_1^4=r_2^4=r_3^4=z.
$$
Set $c_i=r_i^2$, $C=\langle c_1,c_2,c_3\rangle$ and
$K=\langle c_1c_2c_3\rangle$. Then $|C|=16$ and $(c_1c_2c_3)^2=z$, so $|K|=4$. The three elements $c_iK$ are distinct involutions of $C/K$ whose product is trivial. Identify $C/K$ with $W$ via $c_iK\mapsto w_i$.

For each $U$ and $\delta$ above, put
$$
X=s_2r_3^\delta s_3,\qquad Y=s_1s_3,\qquad
R(u)=r_1^{u_1}r_2^{u_2}r_3^{u_3}.
$$
Let $H$ be generated by $C,X,Y$ and the $R(u)$ with $u\in U$. Each of $X$ and $Y$ inverts two of the $c_i$ and fixes the third. Since $c_i^{-1}=c_iz$, both centralize $c_1c_2c_3$. Thus $K\leq Z(H)$ and $[C,H]\leq\langle z\rangle\leq K$.

In $D/C\cong C_2^6$, the reflection coordinates of $X,Y$ are $011,101$, whereas $R(u)C$ has only rotation coordinates, given by $u$. Hence $H/C\cong V$ via $XC\mapsto x_1$, $YC\mapsto x_2$ and $R(u)C\mapsto u$.
Since $(r_i^a s_i)^2=1$ and $XY=s_1s_2r_3^\delta$, the squares of $R(u),XR(u),YR(u),XYR(u)$ modulo $K$ are, respectively,
$$
\Bigl(\prod_{i=1}^3c_i^{u_i}\Bigr)K,\qquad c_1^{u_1}K,\qquad
c_2^{u_2}K,\qquad c_3^{u_3+\delta}K.
$$
These are precisely $q(u),q(x_1+u),q(x_2+u),q(x_3+u)$, so $H/K$ realizes the prescribed square map.

We check that the values of $B$ span $W$ and that its radical is zero. If $u\in U$ has at least two nonzero coordinates, the values $B(x_i,u)$ span $W$. Such a vector exists except when $U=\langle100\rangle$,
where $B(x_2,u)=w_1$ and $B(x_1,x_2)=w_3$.

For $d=3$, a nonzero radical would force $B$ to factor through a space of dimension at most two, contrary to the spanning condition. For $d\geq4$, no $x_i+u$ belongs to the radical, since $B(x_i,U)=0$ would force $U$ to lie on the $i$th coordinate axis, contrary to
$\dim U\geq2$. For $u\in U$, the equations $B(x_1,u)=B(x_2,u)=0$ force $u=0$.

It follows that $Z(H/K)=(H/K)'=C/K$. Since $H/C$ is elementary abelian, $\Phi(H/K)=C/K$ as well. In particular, $Z(H)\leq C$. An element $\prod_i c_i^{b_i}$ commutes with $X,Y$ precisely when $b_1\equiv b_2\equiv b_3\pmod2$. These elements form $K$ since $c_i^2=z\in K$. Thus $Z(H)=K$, proving that each of the nine groups is capable.

There are therefore four classes of order $32$, four of order $64$ and one of order $128$. To identify the groups in the Small Groups Library, we apply the GAP function IdGroup to the nine quotients $H/K$.
In the order of the representatives above, the resulting pairs are $(32,28),\ (32,27),\ (32,31),\ (32,34)$, $(64,226),\ (64,236),\ (64,216),\ (64,242),\ (128,2281)$. These are the groups in the statement.
\end{proof}

\begin{theorem}\label{thm1}
Let $P$ be a finite $2$-group, $|P|=2^n$, and $\Phi(P)=P'\cong C_4 \times C_2$. Then $P/Z(P)$ is isomorphic to $X\times E$, where $E$ is elementary abelian, and $X$ is one of the following groups: $D_8$, Smallgroup(32,27), Smallgroup(32,28), Smallgroup(64,226). In particular, if $Z(P)$ is cyclic, then $X$ is one of the following groups: Smallgroup(32,27), Smallgroup(32,28), Smallgroup(64,226).
\end{theorem}

\begin{proof}
Let $P'=\langle x\rangle \times \langle y\rangle$, where $|x|=4$, $|y|=2$. From the preceding lemmas, we obtain $P'\cap Z(P)=\langle x^2\rangle$ or $\langle x^2,y\rangle$. Let $\overline{P}=P/Z(P)$. Then we have $\overline{P}'=\langle \overline{x}\rangle\times\langle \overline{y}\rangle$ or $\langle \overline{x}\rangle$. Also, since $\Phi(P)=P'$, we have $\Phi(\overline{P})=\mho_1(\overline{P})=\overline{P}'$.

For any $\overline{g}\in Z(\overline{P})$, $h\in P$, we have $[g,h]\in Z(P)$, hence $[g,h]\in P'\cap Z(P)$. Therefore we have $[g^2,h]=[g,h]^2[g,h,g]=1$, so $Z(\overline{P})$ is elementary abelian. Since $\overline{P}$ has nilpotency class $2$ and
$\exp(\overline{P}')=2$, we have $[\overline{x}^2,\overline{h}]=[\overline{x},\overline{h}]^2=1$ for all $\overline{x},\overline{h}\in\overline{P}$.
Hence $\mho_1(\overline{P})\leq Z(\overline{P})$. Since $\overline{Z_2(P)}=Z(\overline{P})$, we can find in $\overline{Z_2(P)}$ a complement $\overline{H}$ of $\Phi(\overline{P})$, that is,
$$\overline{Z_2(P)}=\Phi(\overline{P})\times \overline{H}.$$
Since $\overline{P}/\Phi(\overline{P})$ is elementary abelian, we can find in $\overline{P}/\Phi(\overline{P})$ a complement $\overline{Q}/\Phi(\overline{P})$ of $\overline{Z_2(P)}/\Phi(\overline{P})$, that is,
$$\overline{P}/\Phi(\overline{P})=\overline{Q}/\Phi(\overline{P})\times \overline{Z_2(P)}/\Phi(\overline{P}).$$
Note that the group $\overline{P}$ is generated by $\overline{Q}$ and $\overline{Z_2(P)}$. But $\overline{Q}$ contains $\Phi(\overline{P})$, while $\overline{Z_2(P)}$ itself is generated by $\overline{H}$ and $\Phi(\overline{P})$. Therefore $\overline{P}$ is generated by $\overline{Q}$ and $\overline{H}$.

Moreover, $\overline{Q}\cap \overline{H}$ is contained in $\overline{Q}\cap \overline{Z_2(P)}=\Phi(\overline{P})$, but at the same time $\overline{Q}\cap \overline{H}$ is contained in $\overline{H}$, so $\overline{Q}\cap \overline{H}$ is contained in $\Phi(\overline{P})\cap \overline{H}=\overline{Z(P)}=1$. Thus we obtain that $\overline{P}$ is generated by $\overline{Q}$ and $\overline{H}$, and $\overline{Q}\cap \overline{H}=1$, also $\overline{H}\subseteq Z(\overline{P})$, therefore $\overline{P}=\overline{Q}\times \overline{H}$. Hence we have
$$\mho_1(\overline{P})=\mho_1(\overline{Q}),~~\Phi(\overline{P})=\Phi(\overline{Q}),~~Z(\overline{P})=Z(\overline{Q})\times \overline{H}.$$

Combining the preceding results, we obtain $\Phi(\overline{Q})\cong Z(\overline{Q})$. Since $\overline{Q}'=\overline{P}'$, we have $\Phi(\overline{Q})=\mho_1(\overline{Q})\leq Z(\overline{Q})$, hence
$$\Phi(\overline{Q})=\mho_1(\overline{Q})=\overline{Q}'=Z(\overline{Q}).$$

Since $\overline{P}=\overline{Q}\times\overline{H}$,
we have $Q\cap H=Z(P)$, $[Q,H]\leq Z(P)$ and $P=QH$.
We claim that $Z(Q)=Z(P)$. Suppose, to the contrary,
that there exists $x\in Z(Q)\setminus Z(P)$.
Since $Z(\overline{Q})=\mho_1(\overline{Q})
=\overline{Q}'$, we have $\overline{x}\in\overline{Q}'$,
whence $x\in Q'Z(P)$.
For any $h\in H$, the inclusion $[Q,H]\leq Z(P)$
implies that the map $q\mapsto[q,h]$ is a homomorphism
from $Q$ to $Z(P)$. Hence $[Q',H]=1$, and consequently
$[x,H]=1$. Then we obtain $x\in Z(P)$, a contradiction. Therefore $Z(Q)=Z(P)$, and $\overline{Q}=Q/Z(Q)$ is a capable $2$-group.

In summary, $\overline{Q}$ is a capable $2$-group of class $2$, and $\Phi(\overline{Q})=\mho_1(\overline{Q})=\overline{Q}'=Z(\overline{Q})\cong C_2$ or $C_2\times C_2$.

When $\overline{Q}'\cong C_2$, by Lemma~\ref{Beyl}, $\overline{Q}\cong D_8$.

When $\overline{Q}'\cong C_2\times C_2$, by Theorem~\ref{capable}, $\overline{Q}$ has $9$ possible structures, and in this case $P'\cap Z(P)=\langle x^2\rangle$.

Let $\phi:P\to P/Z(P)$ be the natural projection and write $|Z(P)|=2^m$. For each $u\in P/Z(P)$, let $u'$ denote a chosen lift of $u$ in $P$.

Since $\Phi(P)=P'$, all squares and commutators in $P$ belong to $P'$. Moreover, $P'\cap Z(P)=\langle x^2\rangle$. Hence, whenever \(u,v\in P'\) satisfy $\phi(u)=\phi(v)$, we have $uv^{-1}\in\langle x^2\rangle$. In particular, $u^2=v^2$, $[u,g]=[v,g]$ for every $g\in P$. Then we discuss the cases separately below.

(1)$\overline Q\cong\operatorname{SmallGroup}(32,27)=\langle a,b,c,d,e|a^2=b^2=c^2=d^2=e^2=1, [a,e]=c, [b,e]=d, [a,b]=[a,c]=[a,d]=[b,c]=[b,d]=[c,d]=[c,e]=[d,e]=1\rangle$

(2)$\overline Q\cong\operatorname{SmallGroup}(32,28)=\langle a,b,c,d,e| a^2=c^2=d^2=e^2=1, b^2=d, [a,b]=d, [a,c]=e, [a,d]=[a,e]=[b,c]=[b,d]=[b,e]=[c,d]=[c,e]=[d,e]=1\rangle$

(3)$\overline Q\cong\operatorname{SmallGroup}(32,31)$. Then $P/Z(P)=\langle a,b,c\rangle\times\langle g_1\rangle\times\langle g_2\rangle\times\cdots\times\langle g_{n-m-5}\rangle$, where $a^4=b^4=g_i^2=1, a^2=c^2, [a,b]=1, [a,c]=a^2, [b,c]=a^2b^2$, all the remaining commutators are equal to $1$.

Let $\phi(a')=a$, $\phi(b')=b$, $\phi(c')=c$, $\phi(g_i')=g_i$, $i=1,2,\cdots,n-m-5$.

Since $[a',b'],[g_i',a']\in Z(P)\cap P'$, we have $[(a')^2,b']=[a',b']^2[a',b',a']=1$, $[(a')^2,g_i']=[a',g_i']^2[a',g_i',a']=1$. In addition, since $a^2=c^2$, we have $(a')^2(c')^{-2}\in Z(P)$, and hence $[(a')^2,c']=[(c')^2,c']=1$. Therefore $(a')^2\in Z(P)$, i.e. $a^2=1$, a contradiction!

(4)$\overline Q\cong\operatorname{SmallGroup}(32,34)$. Then $P/Z(P)=\langle a,b,c\rangle\times\langle g_1\rangle\times\langle g_2\rangle\times\cdots\times\langle g_{n-m-5}\rangle$, where $a^4=b^4=c^2=g_i^2=1, [a,b]=1, [a,c]=a^2, [b,c]=b^2$, all the remaining commutators are equal to $1$.

Let $\phi(a')=a$, $\phi(b')=b$, $\phi(c')=c$, $\phi(g_i')=g_i$, $i=1,2,\cdots,n-m-5$.

Since $[a',b'],[g_i',a'],[g_i',b']\in Z(P)\cap P'$, we compute that $[(a')^2,b']=[(a')^2,g_i']=[(b')^2,a']=[(b')^2,g_i']=[(a'b')^2,a']=[(a'b')^2,g_i']=[(a'b')^2,b']=1$. Since $(a')^2,(b')^2\notin Z(P)$, we have $1\neq[(a')^2,c']=[a',c']^2\in Z(P)\cap P'$, $1\neq[(b')^2,c']=[b',c']^2\in Z(P)\cap P'$, hence $[(a')^2,c']=[(b')^2,c']=x^2$. Therefore $[(a'b')^2,c']=[a'b',c']^2[a'b',c',a'b']=[a',c']^2[b',c']^2=1$. From the above we obtain $(a'b')^2\in Z(P)$, and further $(a')^2Z(P)=(b')^2Z(P)$, i.e. $a^2=b^2$, a contradiction!

(5)$\overline Q\cong\operatorname{SmallGroup}(64,216)$. Then $P/Z(P)=\langle a,b,c,d,e,f \rangle\times\langle g_1\rangle\times\langle g_2\rangle\times\cdots\times\langle g_{n-m-6}\rangle$, where $a^2=b^2=c^2=e^2=f^2=g_i^2=1, d^2=a, [c,d]=a, [c,e]=b, [c,f]=a, [d,e]=a$, all the remaining commutators are equal to $1$.

Let $\phi(c')=c$, $\phi(d')=d$, $\phi(e')=e$, $\phi(f')=f$, $\phi(g_i')=g_i$, $i=1,2,\cdots,n-m-6$. By the conditions we may assume $a'=[c',d']$, $b'=[c',e']$, then $a',b'\in P'$. We compute:
$$[a',f']=[a'z_1,f']=[(d')^2,f']=[d',f']^2[d',f',d']=1.$$
$$1=[c',(f')^2]=[c',f']^2[c',f',f']=(a')^2[a',f'].$$
$$1=[(c')^2,d']=[c',d']^2[c',d',c']=(a')^2[a',c'].$$
$$[a',e']=[(d')^2,e']=[d',e']^2[d',e',d']=(a')^2[a',d']=(a')^2.$$

Thus $(a')^2=[a',c']=[a',e']=[a',f']=1$. Since $[a', c', e'][c', e', a'][e', a', c']=1$, so $[a',b']=1$. For any $g_i'\in P$, since $[c', d', g_i'][d', g_i', c'][g_i', c', d']=1$, thus $[a',g_i']=1$. In addition, clearly $[a',d']=1$. Therefore $a'\in Z(P)$, i.e. $a=1$, a contradiction!

(6)$\overline Q\cong\operatorname{SmallGroup}(64,226)=\langle a,b,c,d,e,f|a^2=b^2=c^2=d^2=e^2=f^2=1, [a,b]=c, [d,e]=f, [a,c]=[a,d]=[a,e]=[a,f]=[b,c]=[b,d]=[b,e]=[b,f]=[c,d]=[c,e]=[c,f]=[d,f]=[e,f]=1\rangle$

(7)$\overline Q\cong\operatorname{SmallGroup}(64,236)$. Then $P/Z(P)=\langle a,b,c,d,e,f \rangle\times\langle g_1\rangle\times\langle g_2\rangle\times\cdots\times\langle g_{n-m-6}\rangle$, where $a^2=b^2=c^2=g_i^2=1, d^2=b, e^2=a, f^2=a, [c,d]=a, [c,e]=b, [d,f]=a$, all the remaining commutators are equal to $1$.

Let $\phi(c')=c$, $\phi(d')=d$, $\phi(e')=e$, $\phi(f')=f$, $\phi(g_i')=g_i$, $i=1,2,\cdots,n-m-6$. By the conditions we may assume $a'=[c',d']$, $b'=[c',e']$, so $a',b'\in P'$. We compute:
$$[b',e']=[(d')^2,e']=[d',e']^2[d',e',d']=1.$$
$$[c',a']=[c',(f')^2]=[c',f']^2[c',f',f']=1.$$
$$1=[(c')^2,d']=[c',d']^2[c',d',c']=(a')^2[a',c'].$$
$$[c',a']=[c',(e')^2]=[c',e']^2[c',e',e']=(b')^2[b',e'].$$

Thus $(a')^2=(b')^2=1$. Since $[a', c', e'][c', e', a'][e', a', c']=1$, we have $[a',b']=1$. Therefore $P'=\langle a',b',Z(P)\cap P'\rangle\ncong C_4\times C_2$, a contradiction!

(8)$\overline Q\cong\operatorname{SmallGroup}(64,242)$. Then $P/Z(P)=\langle a,b,c,d,e,f \rangle\times\langle g_1\rangle\times\langle g_2\rangle\times\cdots\times\langle g_{n-m-6}\rangle$, where $a^2=b^2=c^2=d^2=e^2=f^2=g_i^2=1, [a,e]=d, [a,f]=cd, [b,e]=cd, [b,f]=c$, all the remaining commutators are equal to $1$.

Let $\phi(a')=a$, $\phi(b')=b$, $\phi(e')=e$, $\phi(f')=f$, $\phi(g_i')=g_i$, $i=1,2,\cdots,n-m-6$. By the conditions we may assume $c'=[b',f']$, $d'=[a',e']$. Since
$$[e', c', a'][c', a', e'][a', e', c']=1,$$
$$[a', e', f'][e', f', a'][f', a', e']=1,$$ 
$$[b', e', f'][e', f', b'][f', b', e']=1,$$
we have $[c',d']=1$, $[d',f'][c',e'][d',e']=1$, $[c',f'][d',f'][c',e']=1$. In addition,

$$1=[b',(f')^2]=[b',f']^2[b',f',f']=(c')^2[c',f'].$$  
$$1=[a',(f')^2]=[a',f']^2[a',f',f']=(c'd')^2[c'd',f']=(c')^2(d')^2[c',f'][d',f'].$$  
$$1=[b',(e')^2]=[b',e']^2[b',e',e']=(c'd')^2[c'd',e']=(c')^2(d')^2[c',e'][d',e'].$$
$$1=[a',(e')^2]=[a',e']^2[a',e',e']=(d')^2[d',e'].$$

Thus $(c')^2=(d')^2=1$. Therefore $P'=\langle c',d',Z(P)\cap P'\rangle \ncong C_4\times C_2$, a contradiction!

(9)Suppose that $\overline Q\cong\operatorname{SmallGroup}(128,2281)$. Then $P/Z(P)=\langle a,b,c,d,e,f,g \rangle\times\langle g_1\rangle\times\langle g_2\rangle\times\cdots\times\langle g_{n-m-7}\rangle$, where $a^2=b^2=c^2=g_i^2=1, d^2=f^2=g^2=a, e^2=b, [c,d]=[c,g]=[d,f]=a, [c,e]=[c,f]=[d,e]=b$, all the remaining commutators are equal to $1$.

Let $\phi(c')=c$, $\phi(d')=d$, $\phi(e')=e$, $\phi(f')=f$, $\phi(g')=g$,  $\phi(g_i')=g_i$, $i=1,2,\cdots,n-m-7$. By the conditions we may assume $a'=[c',d']$, $b'=[c',e']$.  

$$[d',a']=[d',(g')^2]=[d',g']^2[d',g',g']=1.$$
$$[f',a']=[f',(g')^2]=[f',g']^2[f',g',g']=1.$$
$$[d',a']=[d',(f')^2]=[d',f']^2[d',f',f']=(a')^2[a',f'].$$
$$1=[(c')^2,d']=[c',d']^2[c',d',c']=(a')^2[a',c'].$$
$$[b',f']=[(e')^2,f']=[e',f']^2[e',f',e']=1.$$
$$[c',a']=[c',(f')^2]=[c',f']^2[c',f',f']=(b')^2[b',f'].$$

Thus $(a')^2=(b')^2=1$. Since $[a', c', e'][c', e', a'][e', a', c']=1$, we have $[a',b']=1$. Therefore $P'=\langle a',b',Z(P)\cap P'\rangle\ncong C_4\times C_2$, a contradiction!

In particular, $\overline{Q}$ is isomorphic to one of Smallgroup(32,27), Smallgroup(32,28), Smallgroup(64,226).

In summary, if $Z(P)$ is cyclic, then $P'\cap Z(P)$ is cyclic. By Lemma~\ref{dercapcen}, we have $P'\cap Z(P)\cong C_2$. Since $E$ is elementary abelian, it follows that $X'\cong\overline{P}'
\cong P'/(P'\cap Z(P))\cong C_2\times C_2$. As $D_8'\cong C_2$, the case $X\cong D_8$ is excluded.
Hence $X$ is isomorphic to one of SmallGroup(32,27),
SmallGroup(32,28) and SmallGroup(64,226).
\end{proof}

Now consider the case where $Z(P)$ is cyclic. By Lemma~\ref{expP} and Lemma~\ref{center}, we know that $\exp(P)=8$, and $Z(P)\cong C_2$ or $C_4$. Next we consider the isomorphism classification of $P$.

\begin{lemma}\label{lemcenter}
Let $P$ be a finite $2$-group with $\Phi(P)=P'\cong C_4\times C_2$ and $Z(P)=\langle z\rangle\cong C_4$. Put $w=z^2$. There exists a maximal subgroup $M$ of $P$ not containing $z$. For every such $M$,
$$P=MZ(P),\quad Z(M)=M\cap Z(P)=\langle w\rangle,
\quad \Phi(M)=M'=P',\quad M/Z(M)\cong P/Z(P),$$
In particular, $P$ is the central product
$$P\cong M*C_4
\cong (M\times\langle\zeta\rangle)/\langle(w,\zeta^2)\rangle,
\qquad |\zeta|=4.$$
Conversely, if $M$ is a finite $2$-group with
$\Phi(M)=M'\cong C_4\times C_2$ and $Z(M)=\langle w\rangle\cong C_2$, then this central product satisfies the hypotheses on $P$.
\end{lemma}

\begin{proof}
By Lemma~\ref{dercapcen}, $P'\cap Z(P)$ is nontrivial and elementary abelian. Since $Z(P)$ is cyclic, $P'\cap Z(P)=\langle w\rangle$. Thus $z\notin\Phi(P)$, so some maximal subgroup of $P$ omits $z$.

Let $M$ be any such subgroup. Maximality gives $P=MZ(P)$, and $w\in\Phi(P)\leq M$ gives $M\cap Z(P)=\langle w\rangle$. Every element of $Z(M)$ centralizes both $M$ and $Z(P)$, so $Z(M)=M\cap Z(P)$. Hence $M/Z(M)\cong P/Z(P)$. Since $Z(P)$ is central, $M'=P'$. As $M^2\leq\Phi(P)=M'$, we obtain $\Phi(M)=M^2M'=M'$.
The epimorphism $M\times\langle\zeta\rangle\to P$ given by
$(m,\zeta^j)\mapsto mz^j$ has kernel $\langle(w,\zeta^2)\rangle$, which gives the asserted central product.

Conversely, form the indicated quotient and denote the image of $\zeta$ by $z$. The kernel meets each direct factor trivially, so we may identify both factors with their images. Then $z^2=w$, $|P|=2|M|$, and $mz^j$ is central if and only if $m\in Z(M)=\langle w\rangle$. Thus $Z(P)=\langle z\rangle\cong C_4$
and $P/Z(P)\cong M/Z(M)$. The subgroup $(M')^2$ is characteristic of order two in $M$, so $(M')^2=Z(M)=\langle w\rangle$. It follows that $(mz^j)^2=m^2w^j\in M'$ for all $m\in M$ and
$j\in\mathbb Z$. Since $P'=M'$, we conclude that
$\Phi(P)=P^2P'=P'\cong C_4\times C_2$.
\end{proof}

\begin{theorem}\label{thm:center-c2}
Let $P$ be a finite $2$-group satisfying $\Phi(P)=P'\cong C_4\times C_2, Z(P)\cong C_2,$ and $P/Z(P)\cong\operatorname{SmallGroup}(32,27)\times E,$ where $|P|=2^n$ and $E\cong C_2^r$. Then $r=n-6\geq0$. In the presentations below, $k\geq0$, and an empty index range contributes no generators or relations. 

If $n=2k+6$ is even, there are four isomorphism classes as follows:

(i) $P\cong \bigl((D_8*D_8)\rtimes C_2\bigr)*D_8^{*k}
\cong \bigl\langle a,b,c,d,e,z,g_1,\ldots,g_{2k}
\bigm| z^2=a^2=b^2=d^2=e^2=g_i^2=1$,
$c^2=z$, $[a,c]=[a,d]=[b,c]=[c,e]=z$,
$[a,e]=c$, $[b,e]=d$,
$[g_{2j-1},g_{2j}]=z$
$(1\leq i\leq 2k,\ 1\leq j\leq k)\bigr\rangle$,
where all other commutators are trivial.

(ii) $P\cong \bigl((D_8*Q_8)\rtimes C_2\bigr)*D_8^{*k} \cong \bigl\langle a,b,c,d,e,z,g_1,\ldots,g_{2k} \bigm| z^2=a^2=d^2=e^2=g_i^2=1$, $b^2=c^2=z$, $[a,c]=z$, $[a,d]=z$, $[a,e]=c$, $[b,c]=z$, $[b,e]=d$, $[c,e]=z$, $[g_1,g_2]=[g_3,g_4]=\cdots=[g_{n-7},g_{n-6}]=z$ $(1\leq i\leq 2k,\ 1\leq j\leq k)\bigr\rangle$, where all other commutators are trivial.

(iii)$P\cong \bigl(C_4^2\rtimes C_2^2\bigr)*D_8^{*k}
\cong \langle a,b,c,d,e,z,g_1,\ldots,g_{2k} \mid z^2=a^2=b^2=d^2=g_i^2=1, c^2=e^2=z, [a,c]=[a,d]=[b,c]=[c,e]=z, [a,e]=c, [b,e]=d,
[g_{2j-1},g_{2j}]=z \ (1\leq i\leq 2k,\ 1\leq j\leq k)\rangle$, where all other commutators are trivial.

(iv) $P\cong \bigl((C_4\rtimes Q_8)\rtimes C_2\bigr)*D_8^{*k}
\cong \bigl\langle a,b,c,d,e,z,g_1,\ldots,g_{2k}
\bigm| z^2=a^2=d^2=g_i^2=1$,
$b^2=c^2=e^2=z$, $[a,c]=[a,d]=[b,c]=[c,e]=z$,
$[a,e]=c$, $[b,e]=d$,
$[g_{2j-1},g_{2j}]=z$
$(1\leq i\leq 2k,\ 1\leq j\leq k)\bigr\rangle$,
where all other commutators are trivial.

When $n=6$, we have $k=0$, and the factor $D_8^{*k}$, the generators $g_i$ and all relations involving them are omitted.

If $n=2k+7$ is odd, there are four isomorphism classes as follows:

(i)$P\cong \Bigl(\bigl((D_8*D_8)\times C_2\bigr)\rtimes C_2\Bigr)*D_8^{*k}
\cong \bigl\langle a,b,c,d,e,z,g_1,\ldots,g_{2k+1}
\bigm| z^2=a^2=b^2=d^2=e^2=g_i^2=1$,
$c^2=g_{2k+1}^2=z$, $[a,c]=[a,d]=[b,c]=[c,e]=z$,
$[a,e]=c$, $[b,e]=d$, $[b,g_{2k+1}]=z$,
$[g_{2j-1},g_{2j}]=z$
$(1\leq i\leq 2k,\ 1\leq j\leq k)\bigr\rangle$,
where all other commutators are trivial.

(ii)$P\cong \Bigl(\bigl((D_8*Q_8)\times C_2\bigr)\rtimes C_2\Bigr)*D_8^{*k}
\cong \bigl\langle a,b,c,d,e,z,g_1,\ldots,g_{2k+1}
\bigm| z^2=a^2=d^2=e^2=g_i^2=1$,
$b^2=c^2=g_{2k+1}^2=z$, $[a,c]=[a,d]=[b,c]=[c,e]=z$,
$[a,e]=c$, $[b,e]=d$, $[b,g_{2k+1}]=z$,
$[g_{2j-1},g_{2j}]=z$
$(1\leq i\leq 2k,\ 1\leq j\leq k)\bigr\rangle$,
where all other commutators are trivial.

(iii) $P\cong \bigl((D_8\times C_2^2)\rtimes C_2^2\bigr)*D_8^{*k}
\cong \bigl\langle a,b,c,d,e,z,g_1,\ldots,g_{2k+1}
\bigm| z^2=a^2=d^2=e^2=g_i^2=b^2=1$,
$c^2=z$, $[a,c]=[a,d]=[b,c]=[c,e]=z$,
$[a,e]=c$, $[b,e]=d$, $[b,g_{2k+1}]=z$,
$[g_{2j-1},g_{2j}]=z$
$(1\leq i\leq 2k+1,\ 1\leq j\leq k)\bigr\rangle$,
where all other commutators are trivial.

(iv)$P\cong \bigl((Q_8\times C_2^2)\rtimes C_2^2\bigr)*D_8^{*k}
\cong \bigl\langle a,b,c,d,e,z,g_1,\ldots,g_{2k+1}
\bigm| z^2=a^2=b^2=d^2=g_i^2=1$,
$c^2=e^2=z$, $[a,c]=[a,d]=[b,c]=[c,e]=z$,
$[a,e]=c$, $[b,e]=d$, $[b,g_{2k+1}]=z$,
$[g_{2j-1},g_{2j}]=z$
$(1\leq i\leq 2k+1,\ 1\leq j\leq k)\bigr\rangle$,
where all other commutators are trivial.
\end{theorem}

\begin{proof}
Put $Z=Z(P)=\langle z\rangle$ and $Q=P/Z$, and denote images in $Q$ by bars. Comparing orders gives $r=n-6$. In the factor $\operatorname{SmallGroup}(32,27)$ choose generating involutions $\bar a,\bar b,\bar e$ with $[\bar a,\bar b]=1$ such that $[\bar a,\bar e]$ and $[\bar b,\bar e]$ form a basis of $Q'$. Since $|Q'|=4$, we have $Z\leq P'$. As $P'\cong C_4\times C_2$ is abelian and $P'/Z\cong Q'$, squaring induces a nonzero linear
map $P'/Z\to Z$. Changing the basis of $\langle\bar a,\bar b\rangle$ accordingly, we may take lifts with
$$c=[a,e],\qquad d=[b,e],\qquad
P'=\langle c\rangle\times\langle d\rangle,\qquad c^2=z,\quad d^2=1.$$

Since $a^2,b^2,e^2\in Z$, the identities $a^e=ac$ and $b^e=bd$ give $[a,c]=[c,e]=z$ and $[b,d]=[d,e]=1$.
Conjugating $[a,b]\in Z$ by $e$ gives $[a,b]=[ac,bd]=[a,b][a,d][c,b]$, so $[a,d]=[b,c]$.
Every lift $g$ of an element of $E$ satisfies $[g,P]\leq Z$, and hence centralizes $P'$. Thus $[a,d]=1$ would imply $d\in Z$, contrary to $\bar d\ne1$. It follows that $[a,d]=[b,c]=z$.

Define the alternating form $B$ on $E$ by
$[\widetilde u,\widetilde v]=z^{B(u,v)}$ and put $R=\operatorname{rad}B$. The linear map
$$Q'\oplus R\longrightarrow Z^3,\qquad
\bar x\longmapsto([x,a],[x,b],[x,e])$$
is injective, since each lift in its domain already centralizes $P'$ and the lifts of $E$. Hence $\dim R\leq1$. As $\operatorname{rank}B$ is even, $\dim R=r-2k$  for $k=\lfloor r/2\rfloor$.

Choose a complement $U$ to $R$ and lifts $g_1,\ldots,g_{2k}$ of a symplectic basis of $U$. Multiplying $g_i$ by $c$ changes its
square by $z$ without altering the pairings. In $Q$ this amounts to choosing another complement to $Q'$ in $Z(Q)$. We may thus assume $g_i^2=1$ and $[g_{2j-1},g_{2j}]=z$, with all other pairs commuting.
For $x\in\{a,b,e\}$, nondegeneracy on $U$ gives $t_x\in U$ such that $[\widetilde u,x]=z^{B(u,t_x)}$ for all $u\in U$. Replacing $x$ by $x\widetilde t_x$ makes it commute with every $g_i$. Redefining $c=[a,e]$ and $d=[b,e]$ changes them at most by $z$.
The replacements $b\mapsto bd$ and $a\mapsto ad$, when needed, give $[a,b]=1$ and $a^2=1$.

Write $b^2=z^\beta$ and $e^2=z^\varepsilon$.
For $r=2k$, cases \textup{(i)}--\textup{(iv)} correspond, in order, to
$$(\beta,\varepsilon)=(0,0),\ (1,0),\ (0,1),\ (1,1).$$
For $r=2k+1$, let $h=g_{2k+1}$ lift a generator of $R$.
Multiplying $h$ by suitable powers of $c,d$ gives $[h,a]=[h,e]=1$. Then $[h,b]=z$, since otherwise $h\in Z$.
If $h^2=z$, replacing $e$ by $eh$ when necessary gives $e^2=1$ and changes $d$ at most by $z$, yielding cases (i) and (ii). If $h^2=1$, then $(bh)^2=b^2z$ and $[bh,e]=d$. Thus we may take $b^2=1$ when $e^2=1$ and $b^2=1$ when $e^2=z$, as in cases (iii) and (iv), respectively.

To realize these presentations, put $B_0=D_8$ and $B_1=Q_8$. Start with the central product over $Z$ of
$\langle a,d\rangle\cong D_8$, $\langle b,cd\rangle\cong B_\beta$ and the $k$ copies of $D_8$ generated by the paired lifts. When present, adjoin $h$ acting by $b\mapsto bz$ and fixing the other generators. Then adjoin $e$ acting by $a\mapsto ac$, $b\mapsto bd$, $c\mapsto c^{-1}$ and fixing the rest.
Both actions preserve the preceding relations and square to the identity. To adjoin a generator of square $z^\delta$, take the semidirect product with $\langle t\rangle\cong C_4$ acting as indicated and factor out $\langle t^2z^{-\delta}\rangle$. Each step doubles the order. The resulting order is $2^{6+r}$, also the upper bound obtained by collecting words in the presentation. The relations give $P'=\Phi(P)=\langle c,d\rangle$ and the prescribed quotient by $Z$. A central element projects into $Q'\oplus R$, where the commutator
map above sends $\bar c,\bar d$ and, when present, $\bar h$ to $(z,z,z),(z,1,1),(1,z,1)$, respectively. Their independence gives $Z(P)=Z$.

Let $P_0=\langle a,b,c,d,e\rangle$ for even $r$ and
$P_0=\langle a,b,c,d,e,h\rangle$ for odd $r$.
The paired generators give $P=P_0*D_8^{*k}$ over $Z$.
In cases (i) and (ii), put $N=\langle a,d\rangle*\langle b,cd\rangle\cong D_8*B_\beta$. Then $P_0=N\rtimes\langle e\rangle$ for even $r$. For odd $r$, $cdh$ is an involution outside $N$ centralizing $N$, so $P_0=(N\times\langle cdh\rangle)\rtimes\langle e\rangle$.

For even $r$, put $u=be$. In case (iii), $[u,c]=1$ and $u^2=dz\notin\langle c\rangle$, giving
$P_0=(\langle c\rangle\times\langle u\rangle)
\rtimes\langle a,b\rangle\cong C_4^2\rtimes C_2^2$.
In case (iv), $u^2=d\notin\langle c,e\rangle$,
$u^c=u$ and $u^e=u^{-1}$, so
$P_0=(\langle u\rangle\rtimes\langle c,e\rangle)
\rtimes\langle a\rangle\cong(C_4\rtimes Q_8)\rtimes C_2$.

For odd $r$ in cases (iii) and (iv), put
$b_0=bh^\beta$. Since $h^2=1$ and $[b,h]=z$, we have
$b_0^2=b^2z^\beta=1$, $[a,b_0]=1$ and $[b_0,e]=d$.
As $\langle d,h\rangle$ centralizes $\langle c,e\rangle$, we obtain $P_0=(\langle c,e\rangle\times\langle d,h\rangle)
\rtimes\langle a,b_0\rangle\cong(B_\varepsilon\times C_2^2)\rtimes C_2^2$. In each decomposition of $P_0$, the first factor is normal since it contains $P'$. The two factors generate $P_0$ and their orders multiply to $|P_0|=2^{6+r-2k}$, so their intersection is trivial.

Put $K=\langle c,d,g_1,\ldots,g_r\rangle$,
$H=\langle K,a,b\rangle$ and $J=\langle K,e\rangle$.
In $Q$, the map $u\mapsto[u,\bar e]$ on $\bar H$ has kernel $\bar K=Z(Q)$. Thus the involutions outside $\bar H$ form the coset $\bar e\bar K$, and each centralizes precisely $\bar K$ in $\bar H$. Hence $\bar H,\bar J$ are the only maximal elementary abelian subgroups of $Q$. Their orders differ, so every isomorphism preserves
their respective preimages $H,J$.

For any subgroup $L$ with $L^2\leq Z$ define
$$\Delta(L)=|\{x\in L:x^2=1\}|-|\{x\in L:x^2=z\}|.$$
Since $z$ is the unique central involution, $(\Delta(H),\Delta(J))$ is an isomorphism invariant. Each coset modulo $Z$ contributes $2$ or $-2$ according as its square is $1$ or $z$. Each paired factor multiplies the sum by $\sum_{i,j\in\mathbb F_2}(-1)^{ij}=2$.
In $H$, multiplication by $d$ pairs elements of opposite signs whenever the exponent of $a$ is one. Among the remaining elements, multiplication by $c$ cancels those with exponent of $b$ zero. In $J$, multiplication by $c$ cancels those with exponent of $e$ zero.
For $r=2k$, the surviving terms have representatives $bc^i d^j$ in $H$ and $ec^i d^j$ in $J$, up to the paired factors. Their squares are $b^2$ and $e^2$, respectively, for all $i,j\in\mathbb F_2$. Thus
$$(\Delta(H),\Delta(J))=2^{k+3}\bigl((-1)^\beta,(-1)^\varepsilon\bigr).$$
For $r=2k+1$, write $h^2=z^\eta$. On the surviving cosets,
multiplication by $h$ changes squares by $z^{\eta+1}$ in $H$ and by $z^\eta$ in $J$. Hence
$$(\Delta(H),\Delta(J))=2^{k+4}
\begin{cases}
	\bigl((-1)^\beta,0\bigr),&\eta=1,\\
	\bigl(0,(-1)^\varepsilon\bigr),&\eta=0.
\end{cases}$$
For either parity the four ordered pairs are distinct, so the four groups are pairwise nonisomorphic.
\end{proof}

\begin{theorem}\label{thm:center-c4}
Let $P$ be a finite $2$-group satisfying $\Phi(P)=P'\cong C_4\times C_2, Z(P)=\langle z\rangle\cong C_4,$ and $P/Z(P)\cong\operatorname{SmallGroup}(32,27)\times E,$ where $E\cong C_2^m$ and $|P|=2^n$. Then $m=n-7\geq 0$, and for each fixed $n\geq 7$, there is exactly one isomorphism class of such groups.
	
If $n=2k+7$, then $m=2k$ and
$P\cong \bigl((D_8*D_8)\rtimes C_2\bigr)*C_4*D_8^{*k}
\cong \bigl\langle a,b,c,d,e,z,g_1,\ldots,g_{2k}
\bigm| z^4=a^2=b^2=d^2=e^2=g_i^2=1$,
$c^2=z^2$, $[a,c]=[a,d]=[b,c]=[c,e]=z^2$,
$[a,e]=c$, $[b,e]=d$,
$[g_{2j-1},g_{2j}]=z^2$
$(1\leq i\leq 2k,\ 1\leq j\leq k)\bigr\rangle$,
where all other commutators between distinct generators are trivial.

If $n=2k+8$, then $m=2k+1$ and
$P\cong \Bigl(\bigl((D_8*D_8)\times C_2\bigr)
\rtimes C_2\Bigr)*C_4*D_8^{*k}
\cong \bigl\langle a,b,c,d,e,z,g_1,\ldots,g_{2k+1}
\bigm| z^4=a^2=b^2=d^2=e^2=g_i^2=1$,
$c^2=z^2$, $[a,c]=[a,d]=[b,c]=[c,e]=z^2$,
$[a,e]=c$, $[b,e]=d$, $[e,g_{2k+1}]=z^2$,
$[g_{2j-1},g_{2j}]=z^2$
$(1\leq i\leq 2k+1,\ 1\leq j\leq k)\bigr\rangle$,
where all other commutators between distinct generators are trivial.

In both cases, $k\geq0$, $C_4=\langle z\rangle$, and all central
products are taken over $\langle z^2\rangle$. When $k=0$, the factor
$D_8^{*k}$ and the relations involving the paired generators are omitted.
\end{theorem}

\begin{proof}
Comparing orders gives $m=n-7\geq0$. Put $w=z^2$. By Lemma~\ref{lemcenter}, the groups in question are precisely the central products $M*\langle z\rangle$
over $\langle w\rangle$, where $M$ ranges over the groups of order $2^{m+6}$ in Theorem~\ref{thm:center-c2} with $Z(M)=\langle w\rangle$.

For fixed $m$, the four presentations of $M$ differ only in the squares of $b$, $e$ and, when $m$ is odd, $h=g_m$.
In the central product, replacing any of these generators $x$ by $xz$ changes its square by the factor $w$ and preserves all commutators. Thus we may take $b^2=e^2=1$, which gives the stated presentation for $m=2k$.

If $m=2k+1$, we may also take $h^2=w$. Here $[b,h]=w$ and
$[a,h]=[e,h]=1$. Since $[a,cd]=1$ and $[b,cd]=[e,cd]=w$,
replacing $h$ by $h'=hcd$ gives
$$(h')^2=h^2c^2d^2=1,\qquad
[a,h']=[b,h']=1,\qquad [e,h']=w.$$
Since $cd$ commutes with $c$, $d$ and all $g_i$, the remaining relations are unchanged.

All substitutions are reversible, so the four choices of $M$ give a single isomorphism class for each $n\geq7$. Taking $M$ from case (i) of the appropriate parity yields the stated central product decomposition.
\end{proof}

\begin{theorem}\label{the:3228c2}
Let $P$ be a finite $2$-group of order $2^n$ satisfying
$\Phi(P)=P'\cong C_4\times C_2$ and $Z(P)=\langle z\rangle\cong C_2$. Suppose that $P/Z(P)\cong\operatorname{SmallGroup}(32,28)\times E$,
where $E\cong C_2^{\,r}$. Then $r=n-6\geq 0$. For each fixed $n\geq 6$, there are exactly three isomorphism classes if $n$ is even and exactly two if $n$ is odd. In each presentation $z$ is central. When $n>6$, the index in $g_i^2$ ranges from $1$ to $n-6$.

If $n=2k+7$, where $k\geq0$, then $P$ has
the following two isomorphism classes.

(i)$P\cong \bigl((D_{16}\times C_2)\rtimes C_2^2\bigr)*D_8^{*k} \cong \bigl\langle a,b,c,d,e,z,g_1,\ldots,g_{2k+1} \bigm| z^2=a^2=c^2=g_i^2=1$, $b^2=d$, $d^2=e^2=z$, $[a,b]=d$, $[a,c]=e$, $[a,d]=[a,e]=[c,e]=z$, $[b,g_{2k+1}]=z$, $[g_{2j-1},g_{2j}]=z$ $(1\leq i\leq 2k+1,\ 1\leq j\leq k)\bigr\rangle$, where all other commutators are trivial.
	
(ii) $P\cong \bigl((Q_{16}\times C_2)\rtimes C_2^2\bigr)*D_8^{*k} \cong \bigl\langle a,b,c,d,e,z,g_1,\ldots,g_{2k+1} \bigm| z^2=c^2=g_i^2=1$, $b^2=d$, $a^2=d^2=e^2=z$, $[a,b]=d$, $[a,c]=e$, $[a,d]=[a,e]=[c,e]=z$, $[b,g_{2k+1}]=z$, $[g_{2j-1},g_{2j}]=z$ $(1\leq i\leq 2k+1,\ 1\leq j\leq k)\bigr\rangle$, where all other commutators are trivial.

If $n=2k+6$, where $k\geq0$, then $P$ has
the following three isomorphism classes.

(i)$P\cong \bigl((SD_{16}\times C_2)\rtimes C_2\bigr)*D_8^{*k} \cong \bigl\langle a,b,c,d,e,z,g_1,\ldots,g_{2k} \bigm| z^2=a^2=c^2=g_i^2=1$, $b^2=dz$, $d^2=e^2=z$, $[a,b]=d$, $[a,c]=e$, $[a,d]=[a,e]=[c,e]=z$, $[g_{2j-1},g_{2j}]=z$ $(1\leq i\leq 2k,\ 1\leq j\leq k)\bigr\rangle$, where all other commutators are trivial.
	
(ii)$P\cong \bigl((D_{16}\times C_2)\rtimes C_2\bigr)*D_8^{*k} \cong \bigl\langle a,b,c,d,e,z,g_1,\ldots,g_{2k} \bigm| z^2=a^2=c^2=g_i^2=1$, $b^2=d$, $d^2=e^2=z$, $[a,b]=d$, $[a,c]=e$, $[a,d]=[a,e]=[c,e]=z$, $[g_{2j-1},g_{2j}]=z$ $(1\leq i\leq 2k,\ 1\leq j\leq k)\bigr\rangle$, where all other commutators are trivial.
	
(iii)$P\cong \bigl((Q_{16}\times C_2)\rtimes C_2\bigr)*D_8^{*k} \cong \bigl\langle a,b,c,d,e,z,g_1,\ldots,g_{2k} \bigm| z^2=c^2=g_i^2=1$, $b^2=d$, $a^2=d^2=e^2=z$, $[a,b]=d$, $[a,c]=e$, $[a,d]=[a,e]=[c,e]=z$, $[g_{2j-1},g_{2j}]=z$ $(1\leq i\leq 2k,\ 1\leq j\leq k)\bigr\rangle$, where all other commutators are trivial.
\end{theorem}

\begin{proof}
Put $Z=Z(P)=\langle z\rangle$ and $Q=P/Z$. Comparing orders gives $r=n-6$. Choose lifts $a,b,c$ of the standard generators of $\operatorname{SmallGroup}(32,28)$ and put $d=[a,b]$, $e=[a,c]$. As $|P'|=8$ and $|Q'|=4$, we have $Z\leq P'$. Since $Q'=\langle\bar d,\bar e\rangle\leq Z(Q)$, we also have $[P',P]\leq Z$. The quotient relations give
$$a^2=z^\alpha,\qquad b^2=dz^\kappa,\qquad c^2=z^\gamma,\qquad
[b,c]=z^\delta,\qquad d^2,e^2\in Z,$$
with exponents in $\mathbb F_2$.

Since $d=b^2z^\kappa$ and $[b,c]\in Z$, we have $[d,b]=[d,c]=1$. The identities $[a^2,b]=[a^2,c]=[a,c^2]=1$ give $[a,d]=d^2$ and $[a,e]=[c,e]=e^2$. Since $[d,c]=1$ and $[b,c]\in Z$, the three-variable commutator identity gives $[b,e]=1$.
Every lift $g$ of an element of $E$ satisfies $[g,P]\leq Z$ and therefore centralizes $P'$. Since neither $d$ nor $e$ is central, $d^2=e^2=z$. Replace $b$ by $be^\delta$ and redefine $d=[a,b]$. Both $b^2$ and $d$ change by $z^\delta$, so $\kappa$ is unchanged and $[b,c]=1$. Replacing $c$ by $cd^\gamma$ and redefining
$e=[a,c]$ gives $c^2=1$.

Choose lifts $g_i$ of a basis of $E$. If $[g_i,a]=z^{\rho_i}$ and $[g_i,c]=z^{\tau_i}$, replacing $g_i$ by $g_i d^{\rho_i+\tau_i}e^{\tau_i}$ makes it commute with $a,c$ without changing $[g_i,b]$ or $[g_i,g_j]$. This replaces $E$ by another complement to $Q'$ in $Z(Q)$. For $x\in E$ let $g(x)$ be the ordered product of its basis lifts. Define $W,\sigma,q$ by
$$[g(x),g(y)]=z^{W(x,y)},\qquad
[g(x),b]=z^{\sigma(x)},\qquad g(x)^2=z^{q(x)}.$$
Centrality of these commutators makes $\sigma$ linear and $q$ quadratic with polar form $W$. For $R=\operatorname{rad}W$, any $x\in R\cap\ker\sigma$ has $g(x)\in Z$, whence $x=0$. Thus $\dim R\leq1$, and the even rank of $W$ gives $\dim R=r-2k$ for $k=\lfloor r/2\rfloor$.

If $r=2k$, choose $t\in E$ with $W(-,t)=\sigma$.
Replacing $b$ by $bg(t)$ makes $\sigma$ zero and may change $\kappa$. Put $U=E$. If $r=2k+1$, write $R=\langle\bar h\rangle$ and put $h=g(\bar h)$ with $h^2=z^\eta$. Then $\sigma(\bar h)=1$, so $[h,b]=z$ and
$U=\ker\sigma$ complements $R$.

Choose a symplectic basis of $U$ for $W|_U$ and denote its
lifts by $g_1,\ldots,g_{2k}$. In the odd case put $g_{2k+1}=h$. For $t\in U$, replacing $a$ by $ag(t)$ and each $g_i$ $(1\leq i\leq 2k)$ by $g_i d^{W(\bar g_i,t)}$ preserves $[g_i,a]=1$ and induces
$$q|_U\longmapsto q|_U+W(-,t),\qquad
\alpha\longmapsto\alpha+q(t),$$
leaving $\kappa$ unchanged. Since $W|_U$ is nondegenerate, there exists $t\in U$ such that
$W(\bar g_i,t)=q(\bar g_i)$ for all $1\leq i\leq 2k$.
Thus we may assume that $g_i^2=1$ for $1\leq i\leq 2k$
and that the only nontrivial commutators among the $g_i$ are $[g_{2j-1},g_{2j}]=z$ for $1\leq j\leq k$.
We continue to denote the resulting exponent of $a^2$ by $\alpha$.

Since $[b,d]=1$, we have $(ab)^2=a^2b^2d^{-1}=z^{\alpha+\kappa}$.
For $r=2k$, replacing $a$ by $ab$ when $\kappa=1$ and $\alpha=1$ gives the three pairs $(\alpha,\kappa)=(0,1),(0,0),(1,0)$ in the stated order.

For $r=2k+1$, the changes below preserve the normalized relations after resetting $d=[a,b]$ where necessary.
$$
\begin{aligned}
	b\mapsto bh &:\quad (\alpha,\kappa,\eta)\mapsto
	(\alpha,\kappa+\eta+1,\eta),\\
	a\mapsto ah &:\quad (\alpha,\kappa,\eta)\mapsto
	(\alpha+\eta,\kappa+1,\eta),\\
	(a,h)\mapsto(ab,hd) &:\quad (\alpha,\kappa,\eta)\mapsto
	(\alpha+\kappa,\kappa,\eta+1).
\end{aligned}
$$
Indeed, $(bh)^2=b^2h^2z$, $[ah,b]=dz$, $(hd)^2=h^2z$ and
$[hd,ab]=1$. These changes preserve $\nu=\alpha+\kappa\eta$. Applying the last change if $\eta=1$ and then the second if $\kappa=1$ gives $(\alpha,\kappa,\eta)=(\nu,0,0)$.

For existence, start with the central product over $Z$ of
$\langle b\rangle\cong C_8$, $\langle c,e\rangle\cong D_8$
and the $k$ dihedral pairs, with $b^4=z$ and $d=b^2z^\kappa$. For odd $r$, adjoin the involution $h$ acting by $b\mapsto bz$ and fixing the other generators. The assignments $b\mapsto bd^{-1}$, $c\mapsto ce^{-1}$ and $e\mapsto e^{-1}$, fixing the $g_i$, preserve these relations and define an involutory automorphism. Adjoining $a$ with this action and $a^2=z^\alpha$
as in Theorem~\ref{thm:center-c2} gives order $2^{6+r}$, the upper bound from the presentation. The relations give $P'=\Phi(P)=\langle d,e\rangle$. Modulo $Z$ the relations and the order give the prescribed quotient. A central element therefore lies in $\langle d,e,g_1,\ldots,g_r\rangle$. Commuting with the paired generators, then with $b,c,a$, forces it
into $Z$.

Put $L=\langle a,b\rangle$ and $u=de$. Since $b^4=z$, $a^2=z^\alpha$ and $b^a=bd^{-1}=b^{-1}z^\kappa$, $L$ is isomorphic to $SD_{16}$, $D_{16}$ or $Q_{16}$ according as $(\alpha,\kappa)=(0,1)$, $(0,0)$ or $(1,0)$, respectively. The involution $u$ centralizes $L$ and lies outside $Z(L)=Z$, so $u\notin L$. Thus $N=\langle L,u\rangle=L\times\langle u\rangle$ is normal in $P$, since it contains $P'=\langle d,e\rangle$.

Let $T=\langle c\rangle\cong C_2$ for even $r$ and
$T=\langle c,h\rangle\cong C_2^2$ for odd $r$.
The $k$ dihedral pairs give $P=(NT)*D_8^{*k}$ over $Z$.
Since $|NT|=2^{6+r-2k}=|N||T|$, we have $N\cap T=1$ and hence $P=\bigl((L\times\langle u\rangle)\rtimes T\bigr)*D_8^{*k}$. Conjugation by $c$ fixes $b$ and sends $a$ to $ae=ad^{-1}u$ and $u$ to $uz$. For odd $r$, conjugation by $h$ fixes $a$ and $u$ and sends $b$ to $bz$.

Put $K=\langle d,e,g_1,\ldots,g_r\rangle$ and
$H_x=\langle K,x\rangle$ for $x\in\{a,ab,c\}$. Since $\bar K=Z(Q)$ and
$$(\bar a^i\bar b^j\bar c^\ell)^2
=\bar d^{\,j(1+i)}\bar e^{\,i\ell},$$
the nonzero cosets in $Q/Z(Q)$ represented by involutions are precisely those of $\bar a,\overline{ab},\bar c$.
On these three cosets the values of $|[v,Q]|$ are $4,4,2$,
respectively, since $[\bar a,Q]=[\overline{ab},Q]=Q'$ and
$[\bar c,Q]=\langle\bar e\rangle$. Thus every isomorphism
preserves the unordered pair $\{H_a,H_{ab}\}$.

Use the square count $\Delta$ from the proof of Theorem~\ref{thm:center-c2}. Since $d\in Z(K)$ and $d^2=z$, multiplication by $d$ gives
$\Delta(K)=0$. For $x\in\{a,ab\}$ we have
$[x,d]=[x,e]=d^2=e^2=z$, so
$(xd^i e^j)^2=x^2$ for all $i,j\in\mathbb F_2$.
Each paired factor contributes $\sum_{i,j\in\mathbb F_2}(-1)^{ij}=2$. Counting the four choices of exponents of $d,e$ and both elements
of $Z$ gives, for $r=2k$,
$$2^{-k-3}\bigl(\Delta(H_a),\Delta(H_{ab})\bigr)
=\bigl((-1)^\alpha,(-1)^{\alpha+\kappa}\bigr).$$
The three cases have one, two and zero positive entries, respectively, so their unordered pairs are distinct.
For $r=2k+1$, the involution $h$ commutes with $a$ and satisfies $[ab,h]=z$. Summing over the exponent of $h$ doubles the first contribution
and cancels the second, giving
$$\bigl(\Delta(H_a),\Delta(H_{ab})\bigr)
=\bigl((-1)^\alpha 2^{k+4},0\bigr).$$
The sign of the nonzero entry distinguishes the two cases for odd $n$.
\end{proof}

\begin{theorem}\label{the:3228c4}
Let $P$ be a finite $2$-group of order $2^n$ satisfying
$\Phi(P)=P'\cong C_4\times C_2$ and $Z(P)=\langle z\rangle\cong C_4$.
Suppose that $P/Z(P)\cong\operatorname{SmallGroup}(32,28)\times E$,
where $E\cong C_2^{\,m}$. Then $m=n-7\geq 0$, and for each fixed $n\geq 7$ there is exactly one isomorphism class of such groups.
Put $w=z^2$.

If $n=2k+7$, then
$P\cong \bigl((D_{16}\times C_2)\rtimes C_2\bigr)*C_4*D_8^{*k}
\cong \bigl\langle a,b,c,d,e,z,g_1,\ldots,g_{2k}
\bigm| z^4=a^2=c^2=g_i^2=1$,
$b^2=d$, $d^2=e^2=w$, $[a,b]=d$, $[a,c]=e$,
$[a,d]=[a,e]=[c,e]=w$, $[g_{2j-1},g_{2j}]=w$
$(1\leq i\leq 2k,\ 1\leq j\leq k)\bigr\rangle$,
where all other commutators are trivial.

If $n=2k+8$, then
$P\cong \bigl((D_{16}\times C_2)\rtimes C_2^2\bigr)*C_4*D_8^{*k}
\cong \bigl\langle a,b,c,d,e,z,g_1,\ldots,g_{2k+1}
\bigm| z^4=a^2=c^2=g_i^2=1$,
$b^2=d$, $d^2=e^2=w$, $[a,b]=d$, $[a,c]=e$,
$[a,d]=[a,e]=[c,e]=w$, $[b,g_{2k+1}]=w$,
$[g_{2j-1},g_{2j}]=w$
$(1\leq i\leq 2k+1,\ 1\leq j\leq k)\bigr\rangle$,
where all other commutators are trivial.
\end{theorem}

\begin{proof}
Comparing orders gives $m=n-7\geq0$. By Lemma~\ref{lemcenter}, the groups in question are precisely the central products $M*\langle z\rangle$
over $\langle w\rangle$, where $w=z^2$ and $M$ ranges over the groups of order $2^{m+6}$ in Theorem~\ref{the:3228c2} with $Z(M)=\langle w\rangle$.

For fixed $m$, the presentations of $M$ differ only in the relations $a^2=w^\alpha$ and $b^2=dw^\beta$, where $\alpha,\beta\in\{0,1\}$. Since $z$ is central, the substitutions $a\mapsto az^\alpha$ and $b\mapsto bz^\beta$ preserve all commutators, including $[b,g_m]=w$
when $m$ is odd. Moreover, $z^2=w$ gives
$$(az^\alpha)^2=1,\qquad (bz^\beta)^2=d.$$
These substitutions are reversible and reduce all presentations to the one stated for the given parity of $n$. Hence there is exactly one isomorphism class for each $n\geq7$.

Taking $M$ from case (ii) for $m=2k$ and case (i) for $m=2k+1$ gives the respective central product decompositions.
\end{proof}

\begin{theorem}\label{the64c2}
Let $P$ be a finite $2$-group of order $2^n$ satisfying $\Phi(P)=P'\cong C_4\times C_2$, $Z(P)=\langle z\rangle\cong C_2$, and $P/Z(P)\cong\operatorname{SmallGroup}(64,226)\times E$, where $E\cong C_2^r$. Then $n=7+r$.

If $n=2k+8$, where $k\geq0$, then $P$ is isomorphic to exactly one of the following six groups. The first three groups are of Type~A and the remaining three are of Type~B.
	
(i)$P\cong (D_{16}\rtimes C_2)*D_{16}*D_8^{*k}
\cong \bigl\langle a,b,c,d,e,f,z,g_1,\ldots,g_{2k+1}
\bigm| z^2=a^2=b^2=d^2=e^2=g_i^2=1$,
$c^2=f^2=z$, $[a,b]=c$, $[d,e]=f$,
$[a,c]=[b,c]=[d,f]=[e,f]=z$,
$[b,g_{2k+1}]=z$, $[g_{2j-1},g_{2j}]=z$
$(1\leq i\leq 2k+1,\ 1\leq j\leq k)\bigr\rangle$,
where all other commutators are trivial.

(ii)$P\cong (SD_{16}\rtimes C_2)*D_{16}*D_8^{*k}
\cong \bigl\langle a,b,c,d,e,f,z,g_1,\ldots,g_{2k+1}
\bigm| z^2=b^2=d^2=e^2=g_i^2=1$,
$a^2=c^2=f^2=z$, $[a,b]=c$, $[d,e]=f$,
$[a,c]=[b,c]=[d,f]=[e,f]=z$,
$[b,g_{2k+1}]=z$, $[g_{2j-1},g_{2j}]=z$
$(1\leq i\leq 2k+1,\ 1\leq j\leq k)\bigr\rangle$,
where all other commutators are trivial.

(iii)$P\cong (SD_{16}\rtimes C_2)*SD_{16}*D_8^{*k}
\cong \bigl\langle a,b,c,d,e,f,z,g_1,\ldots,g_{2k+1}
\bigm| z^2=b^2=e^2=g_i^2=1$,
$a^2=c^2=d^2=f^2=z$, $[a,b]=c$, $[d,e]=f$,
$[a,c]=[b,c]=[d,f]=[e,f]=z$,
$[b,g_{2k+1}]=z$, $[g_{2j-1},g_{2j}]=z$
$(1\leq i\leq 2k+1,\ 1\leq j\leq k)\bigr\rangle$,
where all other commutators are trivial.

(iv)$P\cong \bigl((D_{16}*D_{16})\rtimes C_2\bigr)*D_8^{*k} \cong \bigl\langle a,b,c,d,e,f,z,g_1,\ldots,g_{2k+1}
\bigm| z^2=a^2=b^2=d^2=e^2=g_i^2=1$,
$c^2=f^2=z$, $[a,b]=c$, $[d,e]=f$,
$[a,c]=[b,c]=[d,f]=[e,f]=z$,
$[b,g_{2k+1}]=[d,g_{2k+1}]=z$,
$[g_{2j-1},g_{2j}]=z$
$(1\leq i\leq 2k+1,\ 1\leq j\leq k)\bigr\rangle$,
where all other commutators are trivial.

(v)$P\cong \bigl((SD_{16}*D_{16})\rtimes C_2\bigr)*D_8^{*k}
\cong \bigl\langle a,b,c,d,e,f,z,g_1,\ldots,g_{2k+1}
\bigm| z^2=b^2=d^2=e^2=g_i^2=1$,
$a^2=c^2=f^2=z$, $[a,b]=c$, $[d,e]=f$,
$[a,c]=[b,c]=[d,f]=[e,f]=z$,
$[b,g_{2k+1}]=[d,g_{2k+1}]=z$,
$[g_{2j-1},g_{2j}]=z$
$(1\leq i\leq 2k+1,\ 1\leq j\leq k)\bigr\rangle$,
where all other commutators are trivial.

(vi)$P\cong \bigl((SD_{16}*SD_{16})\rtimes C_2\bigr)*D_8^{*k}
\cong \bigl\langle a,b,c,d,e,f,z,g_1,\ldots,g_{2k+1}
\bigm| z^2=b^2=e^2=g_i^2=1$,
$a^2=c^2=d^2=f^2=z$, $[a,b]=c$, $[d,e]=f$,
$[a,c]=[b,c]=[d,f]=[e,f]=z$,
$[b,g_{2k+1}]=[d,g_{2k+1}]=z$,
$[g_{2j-1},g_{2j}]=z$
$(1\leq i\leq 2k+1,\ 1\leq j\leq k)\bigr\rangle$,
where all other commutators are trivial.
	
If $n=2k+7$, where $k\geq0$, then $P$ is isomorphic to exactly one of the following groups. Cases (i)--(vi) occur for all $k\geq0$, whereas cases (vii) and (viii) occur only for $k\geq1$.
	
(i)$P\cong D_{16}*D_{16}*D_8^{*k}
\cong \bigl\langle a,b,c,d,e,f,z,g_1,\ldots,g_{2k}
\bigm| z^2=a^2=b^2=d^2=e^2=g_i^2=1$,
$c^2=f^2=z$, $[a,b]=c$, $[d,e]=f$,
$[a,c]=[b,c]=[d,f]=[e,f]=z$,
$[g_{2j-1},g_{2j}]=z$
$(1\leq i\leq 2k,\ 1\leq j\leq k)\bigr\rangle$,
where all other commutators are trivial.

(ii)$P\cong SD_{16}*D_{16}*D_8^{*k}
\cong \bigl\langle a,b,c,d,e,f,z,g_1,\ldots,g_{2k}
\bigm| z^2=b^2=d^2=e^2=g_i^2=1$,
$a^2=c^2=f^2=z$, $[a,b]=c$, $[d,e]=f$,
$[a,c]=[b,c]=[d,f]=[e,f]=z$,
$[g_{2j-1},g_{2j}]=z$
$(1\leq i\leq 2k,\ 1\leq j\leq k)\bigr\rangle$,
where all other commutators are trivial.

(iii)$P\cong Q_{16}*D_{16}*D_8^{*k}
\cong \bigl\langle a,b,c,d,e,f,z,g_1,\ldots,g_{2k}
\bigm| z^2=d^2=e^2=g_i^2=1$,
$a^2=b^2=c^2=f^2=z$, $[a,b]=c$, $[d,e]=f$,
$[a,c]=[b,c]=[d,f]=[e,f]=z$,
$[g_{2j-1},g_{2j}]=z$
$(1\leq i\leq 2k,\ 1\leq j\leq k)\bigr\rangle$,
where all other commutators are trivial.

(iv)$P\cong SD_{16}*SD_{16}*D_8^{*k}
\cong \bigl\langle a,b,c,d,e,f,z,g_1,\ldots,g_{2k}
\bigm| z^2=b^2=e^2=g_i^2=1$,
$a^2=c^2=d^2=f^2=z$, $[a,b]=c$, $[d,e]=f$,
$[a,c]=[b,c]=[d,f]=[e,f]=z$,
$[g_{2j-1},g_{2j}]=z$
$(1\leq i\leq 2k,\ 1\leq j\leq k)\bigr\rangle$,
where all other commutators are trivial.

(v)$P\cong \bigl((D_{16}*D_8)\rtimes C_2\bigr)*D_8^{*k}
\cong \bigl\langle a,b,c,d,e,f,z,g_1,\ldots,g_{2k}
\bigm| z^2=a^2=b^2=d^2=e^2=g_i^2=1$,
$c^2=f^2=z$, $[a,b]=c$, $[d,e]=f$,
$[a,c]=[a,d]=[b,c]=[d,f]=[e,f]=z$,
$[g_{2j-1},g_{2j}]=z$
$(1\leq i\leq 2k,\ 1\leq j\leq k)\bigr\rangle$,
where all other commutators are trivial.

(vi)$P\cong \bigl((Q_{16}*D_8)\rtimes C_2\bigr)*D_8^{*k}
\cong \bigl\langle a,b,c,d,e,f,z,g_1,\ldots,g_{2k}
\bigm| z^2=d^2=e^2=g_i^2=1$,
$a^2=b^2=c^2=f^2=z$, $[a,b]=c$, $[d,e]=f$,
$[a,c]=[a,d]=[b,c]=[d,f]=[e,f]=z$,
$[g_{2j-1},g_{2j}]=z$
$(1\leq i\leq 2k,\ 1\leq j\leq k)\bigr\rangle$,
where all other commutators are trivial.

(vii)$P\cong (D_{16}\rtimes C_2)*(D_{16}\rtimes C_2)*D_8^{*(k-1)}
\cong \bigl\langle a,b,c,d,e,f,z,g_1,\ldots,g_{2k}
\bigm| z^2=a^2=b^2=d^2=e^2=g_i^2=1$,
$c^2=f^2=z$, $[a,b]=c$, $[d,e]=f$,
$[a,c]=[b,c]=[d,f]=[e,f]=z$,
$[a,g_{2k-1}]=[d,g_{2k}]=z$,
$[g_{2j-1},g_{2j}]=z$
$(1\leq i\leq 2k,\ 1\leq j\leq k-1)\bigr\rangle$,
where all other commutators are trivial.

(viii)$P\cong (SD_{16}\rtimes C_2)*(D_{16}\rtimes C_2)*D_8^{*(k-1)}
\cong \bigl\langle a,b,c,d,e,f,z,g_1,\ldots,g_{2k}
\bigm| z^2=a^2=d^2=e^2=g_i^2=1$,
$b^2=c^2=f^2=z$, $[a,b]=c$, $[d,e]=f$,
$[a,c]=[b,c]=[d,f]=[e,f]=z$,
$[a,g_{2k-1}]=[d,g_{2k}]=z$,
$[g_{2j-1},g_{2j}]=z$
$(1\leq i\leq 2k,\ 1\leq j\leq k-1)\bigr\rangle$,
where all other commutators are trivial.
\end{theorem}

\begin{proof}
Put $Z=\langle z\rangle$, $Q=P/Z$, and let $\pi:P\to Q$ be the natural map. The presentation of $\operatorname{SmallGroup}(64,226)$ gives $Q\cong D_8\times D_8\times E$, where the subscript denotes the order of a dihedral group. Thus $2^n=2\cdot 8^2\cdot 2^r$. In particular, $n=7+r$.
	
Choose lifts $a,b$ of a generating pair of reflections in the first factor and $d,e$ of such a pair in the second factor. Put $c=[a,b]$ and $f=[d,e]$. For indexing purposes write $(x_0,x_1)=(a,b)$ and $(y_0,y_1)=(d,e)$. The squares of these four lifts and all $[x_i,y_j]$ belong to $Z$. Write
$$a^2=z^\alpha,\quad b^2=z^\beta,\quad
d^2=z^\delta,\quad e^2=z^\varepsilon,\quad
[a,d]=z^\mu,$$
where $\alpha,\beta,\delta,\varepsilon,\mu\in\mathbb F_2$. All other commutators between the two pairs of reflection lifts are trivial in the listed presentations. Since $a^2,b^2\in Z$, the identities $[a^2,b]=[a,b^2]=1$ give $c^a=c^b=c^{-1}$. Conjugation by $d,e$, or by any lift of an element of $E$, multiplies $a$ and $b$ by central elements and hence fixes $c$. If $c^2=1$, then $c$ would be central in $P$, contradicting $\pi(c)\ne1$. As $\pi(c)^2=1$, we obtain $c^2=z$. Likewise $f^2=z$, and $[x_i,c]=[y_j,f]=z$, $[x_i,f]=[y_j,c]=[c,f]=1$, $(i,j\in\{0,1\})$.

The images of $c,f$ form a basis of $Q'$. Since $z=c^2$, $\langle c,f\rangle$ contains $Z$ and maps onto $Q'$. Consequently $P'=\langle c,f\rangle=\langle c\rangle\times\langle c^{-1}f\rangle$. A reflection lift $x_i$ may be multiplied by $f$, and $y_j$ by $c$, to change its square by $z$. These replacements preserve the cosets modulo $P'$, the defining relations $[a,b]=c$, $[d,e]=f$, and all commutators with $c$ and $f$,
while the commutators $[x_i,y_j]$ remain in $Z$.
Thus we may temporarily assume that all four reflection lifts are involutions.

Let $K=\pi^{-1}(Z(Q))$ and identify $S=K/P'$ with $Z(Q)/Q'\cong\mathbb F_2^r$. For $v\in K$, the map $x\mapsto[v,x]$ is a homomorphism from $P$ to $Z$, so $[K,P']=1$. Also $v^2\in Z$, since $Z(Q)$ is elementary abelian. Thus for $u,v\in S$ the rule $[\widetilde u,\widetilde v]=z^{W(u,v)}$ defines an alternating bilinear form $W$ on $S$, independent of the representatives in $K$.
	
For $i,j\in\{0,1\}$ and $v\in S$, define $F_{ij}(v)\in\mathbb F_2$ by $x^2=z^{F_{ij}(v)}$ for $x\in x_i y_j\widetilde vP'$. Indeed, $\pi(x)^2=1$. For $m=c^\ell f^p\in P'$ we have $m^2=[m,x]=z^{\ell+p}$, so $(xm)^2=x^2$. In particular the square is constant on the indicated coset.
	
Choose representatives of an ordered basis of $S$ and use their ordered products for all $\widetilde v$. Write $\widetilde v^{\,2}=z^{q(v)}$, $[x_i,\widetilde v]=z^{\lambda_i(v)}$, $[y_j,\widetilde v]=z^{\rho_j(v)}$. The functions $\lambda_i,\rho_j$ are linear. Collecting the ordered products gives $q(u+v)=q(u)+q(v)+W(u,v)$, $F_{ij}(v)=F_{ij}(0)+q(v)+\lambda_i(v)+\rho_j(v)$. It follows that the four functions have common polar form $W$ and that $\sum_{i,j}F_{ij}(v)$ is constant. Replacing the reflection cosets $x_iP',y_jP'$ by their translates by $u_i,v_j\in S$ replaces $F_{ij}(v)$ by $F_{ij}(v+u_i+v_j)$. The possible arrays of translations are exactly the arrays $(w_{ij})$ in $S$ satisfying $\sum_{i,j}w_{ij}=0$. In fact take $u_0=0$, $v_j=w_{0j}$ and $u_1=w_{10}+w_{00}$. These replacements preserve the four directions in $Q/Z(Q)$ and give generators together with $K$. The two defining commutators can change by $z$ only. Redefining them as $c=[a,b]$ and $f=[d,e]$ preserves the relations already proved.
	
Put $R=\operatorname{rad}W$. On $R$ the forms $L_{ij}(w)=F_{ij}(w)+F_{ij}(0)$ are linear. Set $\lambda=L_{10}+L_{00}$, $\rho=L_{01}+L_{00}$. Then $L_{ij}=L_{00}+i\lambda+j\rho$, with $\lambda=(\lambda_1+\lambda_0)|_R$ and $\rho=(\rho_1+\rho_0)|_R$. A central element must lie in $K$. A representative $\widetilde w c^\ell f^p$ commutes with $K$ exactly when $w\in R$. For such $w$, its commutator exponents with $x_0,x_1$ are $\lambda_0(w)+\ell,\lambda_1(w)+\ell$, and those with $y_0,y_1$ are $\rho_0(w)+p,\rho_1(w)+p$. Hence $w$ has a central representative precisely when $\lambda(w)=\rho(w)=0$. Within $P'$, only the elements of $\langle z\rangle$ commute with all four reflection lifts. We conclude that $Z(P)=\langle z\rangle$ is equivalent to injectivity of $$R\longrightarrow\mathbb F_2^2,\qquad w\longmapsto(\lambda(w),\rho(w)).$$ In particular $t=\dim R\leq2$, the forms $\lambda,\rho$ span $R^*$, and $r-t=2s$ is even. After interchanging reflection labels within the factors we may arrange $L_{00}=0$, since $L_{00}$ belongs to the span of $\lambda,\rho$.
	
Choose a complement $U$ to $R$ in $S$ and a symplectic basis $v_1,\ldots,v_{2s}$ of $U$ for $W|_U$. Let $q_0(\sum u_i v_i)=\sum_{j=1}^s u_{2j-1}u_{2j}$. Each function $u\mapsto F_{ij}(u)+F_{ij}(0)+q_0(u)$ is linear on $U$ and therefore has the form $W(u,w_{ij})$ for a unique $w_{ij}\in U$. The sum of these four functions is zero. Nondegeneracy gives $\sum_{i,j}w_{ij}=0$, so the four translations found above can be made simultaneously. The resulting functions have the form $F_{ij}(u+w)=q_0(u)+L_{ij}(w)+m_{ij}$, $u\in U$, $w\in R$. A further translation in $R$ sets $m_{ij}=0$ wherever $L_{ij}\ne0$. To see this, choose a translation with value $m_{ij}$ under each such $L_{ij}$, take zero at the other positions, and add the sum of the four translations at position $(0,0)$. This last correction makes the translations admissible and preserves $m_{00}$ because $L_{00}=0$.
	
Take the reflection lifts to be involutions again. Then $[x_i,y_j]=z^{m_{ij}}$. For every vector $v$ in the chosen basis of $S$, multiply its representative by suitable powers of $c,f$ so that it commutes with $x_0,y_0$. If $D_{ij}(v)=F_{ij}(v)+F_{ij}(0)$, its square and its remaining commutators are now determined by $\widetilde v^{\,2}=z^{D_{00}(v)}$, $[x_1,\widetilde v]=z^{D_{10}(v)+D_{00}(v)}$, $[y_1,\widetilde v]=z^{D_{01}(v)+D_{00}(v)}$. On the symplectic basis these exponents vanish, since $q_0(v_i)=0$. Its representatives $g_i$ therefore have the stated squares and commute with the reflection lifts. On $R$ the three exponents are $0,\lambda(v),\rho(v)$. Its representatives are involutions as well. For $t=1$, interchanging factors if necessary gives either $\lambda\ne0,\rho=0$ or $\lambda=\rho\ne0$. For $t=2$ use the basis of $R$ dual to $\lambda,\rho$.
	
In $Q/Z(Q)$ let $V_1,V_2$ be the images of the two dihedral factors. For a nonzero vector represented by $v\in Q$, the subgroup $[v,Q]$ has rank one exactly when the vector lies in $V_1\cup V_2$. Indeed each nonzero component contributes the central involution of its own factor, independently of the other component. Hence $V_1,V_2$ are the only two-dimensional subspaces consisting of zero and vectors of this kind. In each subspace, exactly two nonzero directions have representatives of square one in $Q$. They are its reflection directions. Thus isomorphisms can permute the four pairs $(i,j)$ only by row and column interchanges and transposition. Each such relabeling is available when choosing generators.
	
For each pair count the cosets with square $1$ minus those with square $z$. The resulting integer is
	$$
	T_{ij}=\sum_{v\in S}(-1)^{F_{ij}(v)}
	=\begin{cases}
		0,&L_{ij}\ne0,\\
		(-1)^{m_{ij}}2^{s+t},&L_{ij}=0 .
	\end{cases}
	$$
Here a nonzero linear form on $R$ takes both values equally often, and each symplectic pair contributes $\sum_{u,v\in\mathbb F_2}(-1)^{uv}=2$. Each entry is independent of the choice of origin and basis in its family of cosets. Up to the indicated relabelings, $(T_{ij})$ is thus a group invariant. It also determines the normalized presentation. Indeed, after a suitable relabeling, the zero pattern determines the pair $(\lambda,\rho)$ up to a change of basis of $R$. The signs determine $m_{ij}$ whenever $L_{ij}=0$, while the remaining $m_{ij}$ have already been normalized to zero. The nondegenerate part has the fixed hyperbolic form $q_0$. Thus two groups with equivalent arrays admit identical normalized presentations. If $t=0$, all four positions have signs. The negative positions are classified by their number, with two possibilities for two positions, adjacent or opposite. If $t=1$, the two signed positions are adjacent when exactly one of $\lambda,\rho$ is nonzero, and opposite when $\lambda=\rho\ne0$. In either case they can be interchanged. If $t=2$, the one signed position can have either sign. These possibilities give respectively six, three plus three, and two distinct normal forms.
	
To match them with the stated presentations, return to the reflection lifts $a,b,d,e$ with the indicated square parameters. Write $(\alpha_0,\alpha_1)=(\alpha,\beta)$ and $(\delta_0,\delta_1)=(\delta,\varepsilon)$. For these lifts,
	$$
	F_{ij}(0)=\alpha_i+\delta_j+
	\begin{cases}
		\mu,&(i,j)=(0,0),\\
		0,&(i,j)\ne(0,0).
	\end{cases}
	$$
The symplectic generators commute with all four reflections, so the sign at a position with $L_{ij}=0$ is $(-1)^{F_{ij}(0)}$. When $t=0$, the negative positions for case (i), $\ldots$, (vi) are respectively none, two adjacent, four, two opposite, one and three. For Type A the signed pairs are $(a,d),(a,e)$, and the three square vectors give zero, two and one negative signs, respectively. For Type B the signed pairs are $(a,e),(b,d)$, and the corresponding counts are zero, one and two. In the case $t=2$, the commutators $[a,h_1]=[d,h_2]=z$ leave $(b,e)$ as the only signed pair. Its sign changes when $\beta$ changes from $0$ to $1$. Thus the parameter lists give precisely the required invariants.

For existence, fix a listed presentation and write $[a,d]=z^\mu$. Choose $A=\langle a,b\rangle$ and $B=\langle d,e\rangle$ as follows. For each pair, take $D_{16}$, $SD_{16}$ or $Q_{16}$ according as
the number of generators of order four is zero, one or two. Indeed, for standard generators $u,v$ with $|u|=8$, the pair $v,vu$ in the appropriate order has the prescribed squares. Its commutator generates $\langle u^2\rangle$ and is inverted by both generators.

If $w\in L'\cap Z(L)$ is an involution, each homomorphism
$\chi:L/L'\to\mathbb F_2$ defines an automorphism
$x\mapsto xw^{\chi(xL')}$ of $L$. These maps commute and square to the identity since they fix $w$
and induce the identity on $L/L'$. Let $z_A,z_B$ be the central involutions of $A,B$. As $a,b$ and $d,e$ give bases modulo $A'$ and $B'$, respectively,
we may let $d$ act on $A$ by $a\mapsto az_A^\mu$, $b\mapsto b$, and let $e$ act trivially.
Set $M=(A\rtimes B)/\langle(z_A,z_B)\rangle$.
Both factors embed in $M$ with intersection $Z=\langle z\rangle$, where $z$ is the common image of $z_A,z_B$.
Thus $|M|=2^7$ and, with $c=[a,b]$ and $f=[d,e]$,
$M'=\langle c\rangle\times\langle c^{-1}f\rangle\cong C_4\times C_2$. For $\mu=0$ we have $M=A*B$. For $\mu=1$, the splitting $M=(A*\langle e,f\rangle)\rtimes\langle d\rangle$ follows from $B=\langle e,f\rangle\rtimes\langle d\rangle$ with $\langle e,f\rangle\cong D_8$.

Since $a,b,d,e$ give a basis of $M/M'$, the same construction with $w=z$ realizes the prescribed actions of the $t$ unpaired generators on $M$. Adjoining the $s$ dihedral pairs by central products over $Z$ gives
$$G=(M\rtimes C_2^t)*D_8^{*s},\qquad
|G|=2^{7+t+2s}=2^n,\qquad G/Z\cong D_8\times D_8\times C_2^r.$$
The generators of $G$ satisfy the prescribed relations.
In the abstract presentation, $\langle c,f\rangle$ is normal of order at most eight with elementary abelian quotient of rank at most $4+r$. Thus the epimorphism onto $G$ is an isomorphism, since $8\cdot2^{4+r}=|G|$.

As all additional commutators lie in $Z\leq M'$ and $G/M'$ is elementary abelian, $\Phi(G)=G'=M'$.
The unpaired directions form a basis of $R$. For $t=1$ the basis vector maps to $(1,0)$ or $(1,1)$ under $(\lambda,\rho)$, while for $t=2$ the two vectors map to $(1,0)$ and $(0,1)$. Thus the map is injective, trivially so for $t=0$, and the criterion above gives $Z(G)=Z$. Hence every listed presentation is realized.
\end{proof}

\begin{theorem}\label{the64c4}
Let $P$ be a finite $2$-group of order $2^n$ such that $\Phi(P)=P'\cong C_4\times C_2$, $Z(P)=\langle z\rangle\cong C_4$, and $P/Z(P)\cong\operatorname{SmallGroup}(64,226)\times E$, where $E\cong C_2^r$. Then $n=8+r$. In the presentations below, put $w=z^2$ and take $[x,y]=x^{-1}y^{-1}xy$. The generator $z$ is central. When $n>8$, the index in $g_i^2$ ranges from $1$ to $n-8$. An empty range contributes no relations.
	
If $n=2k+9$, then $P$ is isomorphic to
exactly one of the following two groups.
	
(i)$P\cong (D_{16}\rtimes C_2)*D_{16}*C_4*D_8^{*k}
\cong \bigl\langle a,b,c,d,e,f,z,g_1,\ldots,g_{2k+1}
\bigm| z^4=a^2=b^2=d^2=e^2=g_i^2=1$,
$c^2=f^2=w$, $[a,b]=c$, $[d,e]=f$,
$[a,c]=[b,c]=[d,f]=[e,f]=w$,
$[b,g_{2k+1}]=w$, $[g_{2j-1},g_{2j}]=w$
$(1\leq i\leq 2k+1,\ 1\leq j\leq k)\bigr\rangle$,
where all other commutators are trivial.

(ii)$P\cong \bigl((D_{16}*D_{16})\rtimes C_2\bigr)*C_4*D_8^{*k}
\cong \bigl\langle a,b,c,d,e,f,z,g_1,\ldots,g_{2k+1}
\bigm| z^4=a^2=b^2=d^2=e^2=g_i^2=1$,
$c^2=f^2=w$, $[a,b]=c$, $[d,e]=f$,
$[a,c]=[b,c]=[d,f]=[e,f]=w$,
$[b,g_{2k+1}]=[d,g_{2k+1}]=w$,
$[g_{2j-1},g_{2j}]=w$
$(1\leq i\leq 2k+1,\ 1\leq j\leq k)\bigr\rangle$,
where all other commutators are trivial.
	
If $n=2k+8$, then $P$ is isomorphic to
exactly one of the following groups. Cases (i) and
(ii) occur for all $k\geq0$, whereas case (iii) occurs only for $k\geq1$.
	
(i)$P\cong D_{16}*D_{16}*C_4*D_8^{*k}
\cong \bigl\langle a,b,c,d,e,f,z,g_1,\ldots,g_{2k}
\bigm| z^4=a^2=b^2=d^2=e^2=g_i^2=1$,
$c^2=f^2=w$, $[a,b]=c$, $[d,e]=f$,
$[a,c]=[b,c]=[d,f]=[e,f]=w$,
$[g_{2j-1},g_{2j}]=w$
$(1\leq i\leq 2k,\ 1\leq j\leq k)\bigr\rangle$,
where all other commutators are trivial.

(ii)$P\cong \bigl((D_{16}*D_8)\rtimes C_2\bigr)*C_4*D_8^{*k}
\cong \bigl\langle a,b,c,d,e,f,z,g_1,\ldots,g_{2k}
\bigm| z^4=a^2=b^2=d^2=e^2=g_i^2=1$,
$c^2=f^2=w$, $[a,b]=c$, $[d,e]=f$,
$[a,c]=[a,d]=[b,c]=[d,f]=[e,f]=w$,
$[g_{2j-1},g_{2j}]=w$
$(1\leq i\leq 2k,\ 1\leq j\leq k)\bigr\rangle$,
where all other commutators are trivial.

(iii)$P\cong (D_{16}\rtimes C_2)*(D_{16}\rtimes C_2)*C_4*D_8^{*(k-1)}
\cong \bigl\langle a,b,c,d,e,f,z,g_1,\ldots,g_{2k}
\bigm| z^4=a^2=b^2=d^2=e^2=g_i^2=1$,
$c^2=f^2=w$, $[a,b]=c$, $[d,e]=f$,
$[a,c]=[b,c]=[d,f]=[e,f]=w$,
$[a,g_{2k-1}]=[d,g_{2k}]=w$,
$[g_{2j-1},g_{2j}]=w$
$(1\leq i\leq 2k,\ 1\leq j\leq k-1)\bigr\rangle$,
where all other commutators are trivial.
\end{theorem}

\begin{proof}
Comparing orders gives $n=8+r$. By Lemma~\ref{lemcenter}, the groups in question are precisely the central products $M*\langle z\rangle$ over $\langle w\rangle$, where $w=z^2$ and $M$ ranges over the groups of order $2^{7+r}$ in Theorem~\ref{the64c2} with $Z(M)=\langle w\rangle$.

For $x\in\{a,b,d,e\}$ with $x^2=w$, replacing $x$ by $xz$ makes it an involution without changing any commutator. These reversible substitutions leave only
the commutator relations to compare. For $r=2k+1$, Types~A and~B give cases (i) and (ii), respectively. For $r=2k$, classes (i)--(iv) of $M$ give case (i), and (v)--(vi) give case (ii). When $k\geq1$, classes (vii) and (viii) give case (iii). In each case the first of the corresponding presentations of $M$ yields the stated product decomposition.

To distinguish these products, let $M$ be any maximal subgroup of $P$ omitting $z$. Since $|P:M|=2$, multiplying each of $a,b,d,e,g_1,\ldots,g_r$
by $z$ if necessary gives lifts in $M$ with unchanged commutators. Using the same letters for these lifts, form the array $(T_{xy})$ of the preceding classification, with $x\in\{a,b\}$ and $y\in\{d,e\}$. Each product $xyg_1^{v_1}\cdots g_r^{v_r}$, $v\in\mathbb F_2^r$,
contributes $1$ or $-1$ to $T_{xy}$ according as its square is $1$ or $w$. Isomorphisms preserve this array up to row and column interchanges and transposition.

Write $r=2s+t$, where $t$ counts the unpaired generators.
Each of the $s$ pairs commutes with $x$ and $y$. A pair with squares $w^\alpha,w^\beta$ therefore contributes the common factor
$$\sum_{u,v\in\mathbb F_2}(-1)^{uv+\alpha u+\beta v}
=2(-1)^{\alpha\beta}.$$
For each unpaired generator $h$, multiplication by $h$ changes the square of a representative in position $(x,y)$ by the factor $h^2[xy,h]$. Thus $T_{xy}\ne0$ precisely when $[xy,h]=h^2$ for every such $h$.

For $r=2k+1$, the sole unpaired generator $h$ satisfies $[b,h]=w$. The two nonzero entries are adjacent in case (i), where $[d,h]=1$, and opposite in case (ii), where $[d,h]=w$, regardless of $h^2$.

For $r=2k$, cases (i) and (ii) have $t=0$. Since $(xy)^2=x^2y^2[x,y]$, the squares of $a,b,d,e$ each
occur twice in the product of the four signs. Only $[a,d]$ can contribute a negative sign, giving
$$\prod_{x,y}T_{xy}=(-1)^\mu 2^{4k},\qquad
[a,d]=w^\mu.$$
Thus the product is positive in case (i) and negative in case (ii). In case (iii), put $h_1=g_{2k-1}$ and $h_2=g_{2k}$. The four pairs $([xy,h_1],[xy,h_2])$ exhaust $\langle w\rangle^2$, so exactly one entry is nonzero. These distinctions hold for every such $M$. Since isomorphisms preserve the family of maximal subgroups not containing the center, the listed groups are pairwise nonisomorphic for each fixed $n$.
\end{proof}

\section{Subgroup complexes of Certain Classes of Finite $2$-Groups}
\label{sec:4}

In this section, we determine the homotopy type of
$X(P)=|\mathcal A_2(P)_{\geq2}|$ for finite $2$-groups $P$
satisfying $\Phi(P)=P'\cong C_4\times C_2$. Since $X(P)$ is contractible whenever $Z(P)$ is noncyclic,
Lemma~\ref{center} reduces the problem to the cases $Z(P)\cong C_2$ and $Z(P)\cong C_4$. We first recall the wedge decomposition due to Bouc and Th\'evenaz \cite{BT} and some results of Bornand on the homotopy types of subgroup complexes of central products. We then determine the dimensions and multiplicities of the spheres occurring in $X(P)$ for each isomorphism class obtained in Section~\ref{sec:3}.

\begin{lemma}\label{lem4.1}\cite[Proposition 4.1]{Bo2}.
Let $P$ be a $2$-group with cyclic center and let $Z=\Omega_1(Z(P))$. Suppose that $P$ contains a normal elementary abelian subgroup $E_0$ of rank 2 and let $M: = C_{P}(E_{0})$. There is then a homotopy equivalence
$${\mathcal A}_2(P)_{\geq 2} \simeq \bigvee_{F \in {\mathcal F}} \Sigma {\mathcal A}_2(C_M(F))_{\geq 2},$$
where ${\mathcal F}=\{F \in {\mathcal A}_2(P)_{> Z} \mid M \cap F = Z\}$ and $\Sigma$ is the suspension operator.
\end{lemma}

Following Bouc and Th\'evenaz \cite{BT}, we regard the
empty complex as a sphere of dimension $-1$ and adopt
the convention $\Sigma\varnothing=S^0$.

\begin{lemma}\label{lempo49}\cite[Proposition~4.9]{Bo2}

(1)If $P=D_8^{*\ell}$ with $\ell\geq1$, then
$\mathcal{A}_2(P)_{\geq2}$ has the homotopy type of a wedge of $2^{\ell(\ell-1)}$ spheres of dimension $\ell-1$.

(2)If $P=D_8^{*\ell}*C_4$ with $\ell\geq0$, then
$\mathcal{A}_2(P)_{\geq2}$ has the homotopy type of a wedge of $2^{\ell^2}$ spheres of dimension $\ell-1$.

(3)If $P=D_8^{*\ell}*Q_8$ with $\ell\geq0$, then
$\mathcal{A}_2(P)_{\geq2}$ has the homotopy type of a wedge of $2^{\ell(\ell+1)}$ spheres of dimension $\ell-1$.
\end{lemma}

\begin{lemma}\label{lem42}\cite[Proposition~4.10]{Bo2}.
Let $m>1$ and $\ell\geq 0$. Let $P=D_8^{\ast\ell}\ast S$, where $S$ is one of the $D_{2^{m+2}}$, $SD_{2^{m+2}}$, $Q_{2^{m+2}}$.

If $S=SD_{2^{m+2}}$, then:

(1)If $\ell=0$, $\mathcal{A}_2(P)_{\geq 2}$ has the homotopy type of a wedge of $2^{m-1}-1$ spheres of dimension $0$.

(2)If $\ell\geq 1$, $\mathcal{A}_2(P)_{\geq 2}$ has the homotopy type of a wedge of $2^{\ell^2}(2^{m-2}(2^\ell+1)-1)$ spheres of dimension $\ell$ and $2^{\ell^2+m-2}(2^\ell-1)$ spheres of dimension $\ell-1$.

Otherwise, $\mathcal{A}_2(P)_{\geq 2}$ has the homotopy type of a wedge of $N$ spheres of dimension $d$, where $N$ and $d$ take the following values.

(1) $N=2^{\ell^2}(2^{m-1}(2^\ell+1)-1)$ and $d=\ell$ if $S=D_{2^{m+2}}$.

(2)$N=2^{\ell^2}(2^{m-1}(2^\ell-1)+1)$ and $d=\ell-1$ if $S=Q_{2^{m+2}}$.
\end{lemma}

\begin{theorem}\label{the3227c2p}
Let $P$ be a group of order $2^n$ with
$\Phi(P)=P'\cong C_4\times C_2$, $Z=Z(P)=\langle z\rangle\cong C_2$, and $P/Z\cong\operatorname{SmallGroup}(32,27)\times C_2^r$. Then $n=6+r$. Put $X(P)=|\mathcal A_2(P)_{\geq2}|$. With the notation in Theorem~\ref{thm:center-c2}, the following hold for $k\geq0$.

If $n=2k+6$, then $X(P)\simeq\bigvee^{\,2^{(k+1)(k+2)}}S^{k+1}$ in cases (i) and (iii), and $X(P)\simeq\bigvee^{\,2^{(k+1)(k+2)}}S^{k}$ in
cases (ii) and (iv).

If $n=2k+7$, then $X(P)$ is contractible in
cases (i) and (ii), whereas $X(P)\simeq\bigvee^{\,2^{(k+2)^2}}S^{k+1}$ in cases
(iii) and (iv).

In particular, $X(P)$ is connected except in cases (ii)
and (iv) for $n=6$, when it has five contractible
connected components.
\end{theorem}

\begin{proof}
Comparing orders gives $n=6+r$. Put
$$K=\langle c,d,g_1,\ldots,g_r\rangle,\qquad
H=\langle K,a,b\rangle,\qquad J=\langle K,e\rangle.$$
For $G\leq P$, write $X(G)=|\mathcal A_2(G)_{\geq2}|$.
By the proof of Theorem~\ref{thm:center-c2}, $H/Z$ and $J/Z$ are the only maximal elementary abelian subgroups of $P/Z$. Thus the largest member of each chain lies in $H$ or $J$, and $H\cap J=K$ gives
$$X(P)=X(H)\cup X(J),\qquad X(H)\cap X(J)=X(K).$$
The subgroup $D=\langle z,d\rangle\leq K$ is elementary abelian of rank two and central in $J$. Hence the inclusions $A\leq AD\geq D$ contract
both $X(J)$ and $X(K)$. Lemma~\ref{lem:gluing} yields
$$X(P)\simeq X(H)\vee X(J)\simeq X(H).$$

Suppose $n=2k+6$. The central product decomposition in the proof of Theorem~\ref{thm:center-c2} gives $H\cong D_8^{*(k+1)}*\langle b,cd\rangle$. The last factor is $D_8$ in cases (i) and (iii) and $Q_8$ in cases (ii) and (iv). The stated homotopy types follow from Lemma~\ref{lempo49}(1) with $\ell=k+2$ and (3) with $\ell=k+1$, respectively.

Suppose $n=2k+7$ and put $h=g_{2k+1}$. The defining relations give $\xi=cdh\in Z(H)\setminus Z$ and $\xi^2=zh^2$. In cases (i) and (ii), $h^2=z$, so adjoining
$\langle z,\xi\rangle$ contracts $X(H)$. In cases (iii) and (iv), $h^2=1$ and $|\xi|=4$. Since $[b,h]=z$, we have $\langle b,h\rangle\cong D_8$. Together with $\langle a,d\rangle$ and the $k$ paired dihedral factors, this gives $k+2$ commuting copies of $D_8$. They generate $H$ together with $\xi$, since $c=\xi dh$. Comparing orders gives $H\cong D_8^{*(k+2)}*C_4$ over $Z$,
so Lemma~\ref{lempo49}(2) applies with $\ell=k+2$.

Only cases (ii) and (iv) for $n=6$ yield
zero-dimensional spheres. The wedge of four copies of $S^0$ consists of five points, giving five contractible components.
\end{proof}

\begin{theorem}\label{the3227c4p}
Let $P$ be a group of order $2^n$ with $\Phi(P)=P'\cong C_4\times C_2$, $Z=Z(P)=\langle z\rangle\cong C_4$, and $P/Z\cong\operatorname{SmallGroup}(32,27)\times C_2^m$.
Then $n=m+7$. Every maximal elementary abelian subgroup of $P$ has rank $\lfloor n/2\rfloor$, and the order complex $X(P)=|\mathcal A_2(P)_{\geq 2}|$ is pure of dimension $\lfloor n/2\rfloor-2$. For $k\geq 0$ we have
\[
X(P)\simeq
\begin{cases}
	\displaystyle\bigvee^{\,2^{(k+2)^2}} S^{k+1}, & n=2k+7,\\[4pt]
	\text{a point}, & n=2k+8.
\end{cases}
\]
Here $\bigvee^N S^d$ denotes a wedge of $N$ copies of $S^d$. In particular, $X(P)$ is connected.
\end{theorem}

\begin{proof}
By Theorem~\ref{thm:center-c4}, $n=m+7$. Write $m=2k+\epsilon$ with $\epsilon\in\{0,1\}$, put $W=\langle z^2\rangle$, and set
$$K=\langle z,c,d,g_1,\ldots,g_m\rangle,\qquad
H=\langle K,a,b\rangle,\qquad J=\langle K,e\rangle.$$
Then $H/Z$ and $J/Z$ are the only maximal elementary abelian subgroups of $P/Z$. Hence every elementary abelian
subgroup of $P$ lies in $H$ or $J$. Since $\langle z^2,d\rangle$ is a central elementary abelian subgroup of rank two in $J$ and is contained in $K$, adjoining this subgroup contracts both $X(J)$ and $X(K)$. Since $H\cap J=K$, Lemma~\ref{lem:gluing} gives $X(P)\simeq X(H)$.

For $G=H,J$, the commutator induces an alternating form on $G/Z$ with values in $W$. Each pair $g_{2j-1},g_{2j}$ contributes a symplectic plane. The remaining symplectic pairs are $(a,d),(b,cd)$ in $H$ and $(e,c)$ in $J$. For $\epsilon=0$, the radicals in $H/Z$ and $J/Z$ are $0$ and $\langle dZ\rangle$, respectively. When $\epsilon=1$, the vectors $g_mZ$ in $H/Z$ and $cg_mZ$ in $J/Z$ each contribute one further radical direction.

Since $x^2\in W$ and $(xz)^2=x^2z^2$ for $x\in G$, projection identifies elementary abelian subgroups containing $W$ with totally isotropic subspaces of $G/Z$. The inverse takes a subspace to the
elements of square one in its abelian preimage.
In both cases maximal totally isotropic subspaces have dimension $k+2+\epsilon$, so every maximal elementary abelian subgroup of $P$ has rank $k+3+\epsilon=\lfloor n/2\rfloor$. Hence $X(P)$ is pure of dimension $\lfloor n/2\rfloor-2$.

If $\epsilon=0$, the indicated pairs in $H$ generate $k+2$ commuting copies of $D_8$ whose central product with $Z$ is $H$. Lemma~\ref{lempo49}(2) with $\ell=k+2$ gives
$$X(P)\simeq X(H)\simeq\bigvee^{\,2^{(k+2)^2}}S^{k+1}.$$
If $\epsilon=1$, adjoining the central subgroup $\langle z^2,g_m\rangle$ contracts $X(H)$. Both homotopy types are connected.
\end{proof}

\begin{theorem}\label{the3228c2p}
Let $P$ be a group of order $2^n$ with $\Phi(P)=P'\cong C_4\times C_2$, $Z=Z(P)=\langle z\rangle\cong C_2$, and $P/Z\cong\operatorname{SmallGroup}(32,28)\times C_2^r$.
Then $n=r+6$. For every class in Theorem~\ref{the:3228c2}, the order complex $X(P)=|\mathcal A_2(P)_{\geq2}|$ has homotopy type
$$X(P)\simeq
	\begin{cases}
		\displaystyle\bigvee^{\,2^{(k+1)^2}}S^k, & n=2k+6,\\[3pt]
		\text{a point}, & n=2k+7,
	\end{cases}
	\qquad k\geq0.$$
Here $\bigvee^N S^k$ denotes a wedge of $N$ copies of $S^k$. For $n=6$ there are three contractible components. For $n\geq7$ the complex is connected.
	
Moreover, put $s=\lceil r/2\rceil$.
If $a^2=z$, then $X(P)$ is pure of dimension $s$.
If $a^2=1$, then $X(P)$ is not pure, and its maximal
simplices have dimensions $s$ and $s+1$.
\end{theorem}

\begin{proof}
Comparing orders gives $n=r+6$. As in the proof of Theorem~\ref{the:3228c2}, put
$$K=\langle d,e,g_1,\ldots,g_r\rangle,\qquad
H_x=\langle K,x\rangle\quad (x\in\{a,ab,c\}).$$
The only nonzero vectors of $P/K$ represented by involutions in $P/Z$ are $aK$, $abK$ and $cK$. Their independence forces every elementary abelian subgroup of $P$ to lie in some $H_x$. Thus the three $X(H_x)$ cover $X(P)$ and intersect pairwise in $X(K)$.

Since $t=de$ is an involution outside $Z$ centralizing $H_a$ and $H_{ab}$, adjoining $\langle z,t\rangle$ contracts $X(H_a)$, $X(H_{ab})$ and $X(K)$. Hence $X(P)\simeq X(H_c)$ by Lemma~\ref{lem:gluing}.
For $r=2k$, the factors $\langle d\rangle$, $\langle c,e\rangle$ and $\langle g_{2j-1},g_{2j}\rangle$ $(1\leq j\leq k)$ give $H_c\cong C_4*D_8^{*(k+1)}$ over $Z$. Lemma~\ref{lempo49}(2) yields
$$X(P)\simeq\bigvee^{\,2^{(k+1)^2}}S^k.$$
For $r=2k+1$, adjoining the central subgroup $\langle z,g_r\rangle$ contracts $X(H_c)$. Thus $X(P)$ is connected except when $n=6$, where $\bigvee^2 S^0$ gives three contractible components.

In each $H_x$, any two maximal elementary abelian subgroups $A,B$ have equal rank. Indeed, $H_x'\leq Z$ and maximality gives $C_A(B)=C_B(A)=A\cap B$, so the commutator pairs $A/(A\cap B)$ and $B/(A\cap B)$ nondegenerately.

Put $s=\lceil r/2\rceil$ and
$T=\langle z,t\rangle\langle g_{2i-1}\mid 1\leq i\leq s\rangle$. This elementary abelian subgroup of rank $s+2$ is maximal in $K$, since $C_K(T)=T\cup dT$ and every element of $dT$ has square $z$. As $|H_x:K|=2$, extending $T$ in each $H_x$ gives maximal ranks $s+2$ or $s+3$. Since $[c,t]=z$, $T$ is maximal in $H_c$.
A maximal elementary abelian subgroup of $H_c$ containing $c$ therefore has rank $s+2$ and is maximal in $P$, as $c$ lies in no other $H_x$.

If $a^2=1$, then $\langle T,a\rangle$ realizes rank $s+3$.
Suppose $a^2=z$, so $(ab)^2=z$ as well. For $x\in\{a,ab\}$
centralizing $T$, every element of $xC_K(T)$ has square $z$ because $[x,d]=d^2=z$. For $x=ab$ and odd $r$, the only remaining case, $[ab,g_r]=z$ and $g_r\in T\cap Z(K)$,
so no element of $abK$ centralizes $T$. Thus $T$ is maximal in all three $H_x$ when $a^2=z$.
The asserted dimensions follow since a maximal chain ending at rank $q$ has dimension $q-2$.
\end{proof}

\begin{theorem}\label{the3228c4p}
Let $P$ be a group of order $2^n$ with
$\Phi(P)=P'\cong C_4\times C_2$, $Z=Z(P)=\langle z\rangle\cong C_4$, and $P/Z\cong\operatorname{SmallGroup}(32,28)\times C_2^m$.
Then $n=m+7$, and the order complex $X(P)=|\mathcal A_2(P)_{\geq2}|$ is contractible.

Moreover, all maximal elementary abelian subgroups of $P$ have rank $\lfloor n/2\rfloor$. Hence $X(P)$ is pure of dimension $\lfloor n/2\rfloor-2$. The number of such subgroups is $(3\cdot 2^{k+1}+1)\prod_{i=1}^{k}(2^i+1)$, where $k=\lfloor m/2\rfloor$ and the empty product is $1$.
\end{theorem}

\begin{proof}
By Theorem~\ref{the:3228c4}, $n=m+7$. In its notation, put
$$K=\langle z,d,e,g_1,\ldots,g_m\rangle,\qquad
H_x=\langle K,x\rangle\quad (x\in\{a,ab,c\}).$$
The involutions of $P/Z$ outside $K/Z$ represent precisely the three independent vectors $aK$, $abK$ and $cK$ in $P/K$. Hence every elementary abelian subgroup of $P$ lies in some $H_x$, and the three $X(H_x)$ cover $X(P)$ with pairwise intersection $X(K)$. Adjoining the central subgroup $\langle z^2,de\rangle$ contracts
$X(H_a)$, $X(H_{ab})$ and $X(K)$, while adjoining
$\langle z^2,dz\rangle$ contracts $X(H_c)$. Thus $X(P)$ is
contractible by Lemma~\ref{lem:gluing}.

Write $m=2k+\epsilon$ with $\epsilon\in\{0,1\}$. For $G=K$ or $H_x$, the correspondence in the proof of Theorem~\ref{the3227c4p} identifies maximal elementary abelian subgroups of rank $q$ in $G$ with maximal totally
isotropic subspaces of dimension $q-1$ in $G/Z$.
On $K/Z$ the commutator form has rank $2k$, one symplectic
plane for each pair $(g_{2i-1},g_{2i})$. Since $eZ$ lies in its radical and $[x,e]=z^2$, the rank increases to $2k+2$ on $H_x/Z$. The respective radical dimensions are $2+\epsilon$ and $1+\epsilon$.

Every maximal totally isotropic subspace contains the radical and projects onto a subspace of half the dimension of the symplectic quotient. Its dimension is therefore $k+2+\epsilon$ in both cases. Thus all maximal elementary abelian subgroups of $K$, the $H_x$ and $P$ have rank $k+3+\epsilon=\lfloor n/2\rfloor$, so
$X(P)$ is pure of dimension $\lfloor n/2\rfloor-2$.

Let $L_j$ count maximal totally isotropic subspaces of a symplectic space of dimension $2j$ over $\mathbb F_2$. Each line $D$ lies in $L_{j-1}$ such subspaces, as $D^\perp/D$ has dimension $2j-2$. Counting incidences gives $(2^j-1)L_j=(2^{2j}-1)L_{j-1}$ for $j\geq1$, with $L_0=1$. Each $H_x$ has $L_{k+1}$ maximal elementary abelian subgroups. The $L_k$ in $K$ occur in all three counts and the others occur once, giving a total of
$3L_{k+1}-2L_k
=\bigl(3\cdot2^{k+1}+1\bigr)\prod_{i=1}^k(2^i+1).\qedhere$
\end{proof}

\begin{theorem}\label{the64c2p}
Let $P$ be a group of order $2^n$ with
$\Phi(P)=P'\cong C_4\times C_2$, $Z=Z(P)=\langle z\rangle\cong C_2$, and $P/Z\cong\operatorname{SmallGroup}(64,226)\times C_2^r$. Then $n=7+r$. Put $X(P)=|\mathcal A_2(P)_{\geq2}|$. With the notation of Theorem~\ref{the64c2}, the following hold for $k\geq0$.

If $n=2k+7$, put $q=2^k$ and $N=2^{(k+1)^2}$.
In cases (i)--(vi), we have
$$X(P)\simeq \left(\bigvee^{NA}S^{k+1}\right)
\vee\left(\bigvee^{NB}S^k\right),$$ where the values of $(A,B)$ are given as follows.

(i)$(A,B)=(8q+4,0)$.

(ii)$(A,B)=(4q+1,4q-3)$.

(iii)$(A,B)=(0,8q-4)$.

(iv)$(A,B)=(4q,4q-4)$.

(v)$(A,B)=(6q+2,2q-2)$.

(vi) $(A,B)=(2q,6q-4)$.
	
For $k\geq1$, $X(P)$ is contractible in cases
(vii) and (viii).

If $n=2k+8$, then in all six cases, $$X(P)\simeq\bigvee^{\,2^{(k+2)^2+1}}S^{k+1}.$$

In particular, $X(P)$ is connected except in cases (ii), (iii) and (vi) for $n=7$, when it has three,
nine and five connected components, respectively.
\end{theorem}

\begin{proof}
Let $\pi:P\to Q=P/Z\cong D_8\times D_8\times C_2^r$ be the natural projection. Then $n=7+r$. Write $X(G)=|\mathcal A_2(G)_{\geq2}|$ and,
in the notation of Theorem~\ref{the64c2}, put
$$K=\pi^{-1}(Z(Q)),\qquad w=c^{-1}f,\qquad M=C_P(w).$$
Apply Lemma~\ref{lem4.1} to the normal elementary abelian subgroup $\Omega_1(P')=\langle z,w\rangle$ of rank two.
Since $w$ centralizes $K$ and has commutator $z$ with each of $a,b,d,e$, an element lies outside $M$ precisely when its image has a reflection in exactly one dihedral factor. For an involution the other component is central, leaving only $aK,bK,dK,eK$. In each coset, $y^2\in Z$ and $(yw)^2=y^2z$, so half the elements are involutions. As $|P:M|=2$, each indexing subgroup is $\langle z,x\rangle$ for a unique pair $\{x,xz\}$ of such involutions.
Thus each coset contributes $|K|/4=2^{r+1}$ summands.

Index the rows of $\left(\begin{smallmatrix}ad&ae\\bd&be\end{smallmatrix}\right)$ by $aK,bK$ and its columns by $dK,eK$. Let $L=\{p,p'\}$ be a row or column and $x$ an involution in the corresponding coset. Since the centralizer of a reflection in $D_8$ is generated by that reflection and the center, the condition defining $M$ gives
$$H_L:=M\cap\pi^{-1}(C_Q(\pi(x)))=\langle K,p,p'\rangle.$$
The homomorphism $H_L\to Z$ given by $y\mapsto[y,x]$ has kernel $C_M(x)$ and sends $w\in Z(M)$ to $z$. Hence
$H_L=C_M(x)\times\langle w\rangle$, and with $J_L=H_L/\langle w\rangle$ we obtain
$$X(P)\simeq\bigvee_L\bigvee^{\,2^{r+1}}\Sigma X(J_L).$$
In $J_L$ we have $f=c$, $[p,p']\in cZ$, and both $p$ and $p'$ invert $c$. Write $r=2s+t$, with $s$ pairs of extra generators and $t\leq2$ unpaired involutions.

Suppose $t=0$, so $s=k$. Put $u=pp'$. Then $u^2\in cZ$, so $u^4=z$ and $p\notin\langle u\rangle$
since $p$ inverts $c$. As $u^p=u^{-1}p^2(p')^2$, $\langle p,p'\rangle$ is $D_{16}$, $SD_{16}$ or $Q_{16}$ according as the number $i$ of involutions in $L$ is $2$, $1$ or $0$. The $k$ pairs give $J_L\cong D_8^{*k}*\langle p,p'\rangle$ over $Z$. For $i=2,1,0$, Lemma~\ref{lem42} with $(m,\ell)=(2,k)$ gives the following pairs of multiplicities of $S^{k+1}$ and $S^k$ in $\Sigma X(J_L)$,
in that order.
$$2^{k^2}(2q+1,0),\qquad 2^{k^2}(q,q-1),\qquad 2^{k^2}(0,2q-1).$$
For $k=i=0$ this uses $\Sigma X(Q_{16})=\Sigma\varnothing=S^0$.

Let $m_i$ count the rows and columns with $i$ involutions.
In cases \textup{(i)}--\textup{(vi)}, the identity
$(xy)^2=x^2y^2[x,y]$ for $x\in\{a,b\}$ and $y\in\{d,e\}$ gives, in order, the following triples $(m_2,m_1,m_0)$.
$$(4,0,0),\quad (1,2,1),\quad (0,0,4),\quad
(0,4,0),\quad (2,2,0),\quad (0,2,2).$$
Since $2^{r+1+k^2}=N$, summing over $L$ gives the stated values of
$$A=(2q+1)m_2+qm_1,\qquad B=(q-1)m_1+(2q-1)m_0.$$

Suppose $t>0$. Put $T=K/\langle w\rangle$, $B_y=\langle T,y\rangle$ for $y\in L$, and let $U$ be generated by the unpaired involutions. The only maximal elementary abelian subgroups of $J_L/Z\cong D_8\times C_2^r$ are $B_p/Z$ and $B_{p'}/Z$. Hence $X(J_L)=X(B_p)\cup X(B_{p'})$ with intersection $X(T)$. Since $U\leq Z(T)$ and $U\cap Z=1$, adjoining $UZ$ contracts $X(T)$. Lemma~\ref{lem:gluing} therefore gives $X(J_L)\simeq X(B_p)\vee X(B_{p'})$.

If $U\to Z$, $h\mapsto[h,y]$, has nontrivial kernel, then $B_y$ has a central involution outside $Z$, so $X(B_y)$ is contractible. For $t=2$ this holds for every entry, proving contractibility in cases (vii) and (viii).

For $t=1$, we have $r=2k+1$ and $U=\langle h\rangle$. If $[y,h]=z$, then $ch$ is central in $B_y$ with $(ch)^2=z$.
The unique involution among $y,ych$ generates a copy of $D_8$ with $h$. Thus $B_y\cong C_4*D_8^{*(k+1)}$, so Lemma~\ref{lempo49}(2) gives $X(B_y)\simeq\bigvee^{\,2^{(k+1)^2}}S^k$. The contributing entries are $bd,be$ in Type~A and $ad,be$ in Type~B. Each occurs in one row and one column, giving
$4\cdot2^{r+1}\cdot2^{(k+1)^2}=2^{(k+2)^2+1}$ spheres of
dimension $k+1$ after suspension.

Only $n=7$ permits $S^0$ summands. The number of components is then $1+2B$, giving three, nine and five in cases (ii), (iii) and (vi), respectively, and one otherwise.
\end{proof}

\begin{theorem}\label{the64c4p}
Let $P$ be a group of order $2^n$ with $\Phi(P)=P'\cong C_4\times C_2$, $Z=Z(P)=\langle z\rangle\cong C_4$, and $P/Z\cong\operatorname{SmallGroup}(64,226)\times C_2^r$. Then $n=8+r$, and the order complex $X(P)=|\mathcal A_2(P)_{\geq2}|$ is connected. With the class labels of Theorem~\ref{the64c4}, we have
$$X(P)\simeq
	\begin{cases}
		\displaystyle\bigvee_{j=1}^{\,2^{(k+2)^2+2}} S^{k+1},
		& n=2k+8,\ k\geq0,\ \text{classes \textup{(i)} and \textup{(ii)}},\\[4pt]
		\text{a point}, & \text{otherwise}.
	\end{cases}
$$
In particular, for $n=8$ both classes give a wedge of $64$ circles.
\end{theorem}

\begin{proof}
Since $P/Z\cong D_8\times D_8\times C_2^r$, we have $n=8+r$. In the notation of Theorem~\ref{the64c4}, put $w=z^2$, $c_0=cz$, $f_0=fz$ and
$$H_{xy}=\langle z,c,f,x,y,g_1,\ldots,g_r\rangle,
\qquad x\in\{a,b\},\quad y\in\{d,e\}.$$
Each dihedral factor has exactly two Klein four subgroups, so the four $H_{xy}/Z$ are precisely the maximal elementary abelian subgroups of $P/Z$. Since the largest subgroup in each chain lies in some
$H_{xy}$, the four $X(H_{xy})$ cover $X(P)$.

In any intersection of two or more distinct $H_{xy}$, the involution $c_0$ is central if the $x$-indices differ, and $f_0$ is central if the $y$-indices differ. Adjoining $\langle w,c_0\rangle$ or $\langle w,f_0\rangle$, respectively, contracts the corresponding intersection of subcomplexes. Lemma~\ref{lem:gluing} therefore gives
$$X(P)\simeq\bigvee_{x,y}X(H_{xy}).$$

Suppose some $g_i$ commutes with all $g_j$. For each $H_{xy}$, write $[g_i,x]=w^\alpha$ and $[g_i,y]=w^\beta$.
Since $[x,c_0]=[y,f_0]=w$ and $[x,f_0]=[y,c_0]=1$,
$g_i c_0^\alpha f_0^\beta$ is a central involution of $H_{xy}$ outside $Z$. All four summands are therefore contractible in both classes for odd $n$ and in class (iii) for even $n$.

In cases (i) and (ii) for $n=2k+8$, write $[x,y]=w^\mu$. Then $\langle x,c_0\rangle$ and $\langle yc_0^\mu,f_0\rangle$ are commuting copies of $D_8$.
Together with the $k$ factors $\langle g_{2j-1},g_{2j}\rangle$ and $\langle z\rangle$, they give the central product $H_{xy}\cong D_8^{*(k+2)}*C_4$ over $\langle w\rangle$. By Lemma~\ref{lempo49}(2), each summand contributes $2^{(k+2)^2}$ spheres of dimension $k+1$. Hence
$$X(P)\simeq\bigvee^{\,2^{(k+2)^2+2}} S^{k+1}.$$
In particular, $X(P)$ is connected in every case. For $n=8$ the formula gives a wedge of $64$ circles.
\end{proof}

\begin{corollary}\label{cor4}
Let $P$ be a finite $2$-group of order $2^n$ satisfying
$\Phi(P)=P'\cong C_4\times C_2$. Put $m=\lfloor n/2\rfloor-3$. If $X(P)$ is not contractible, then
$$X(P)\simeq
\left(\bigvee^{a}S^m\right)
\vee
\left(\bigvee^{b}S^{m+1}\right),$$
where $a,b\geq0$ and $a+b>0$. Moreover, the following hold.

If $n$ is even, then $ab=0$. For each even $n\geq6$, both
possibilities $a>0,\ b=0$ and $a=0,\ b>0$ are realized by
distinct groups of order $2^n$.

If $n$ is odd, then each of the three possibilities
$a=0$, $b=0$ and $ab\neq0$ occurs.
\end{corollary}

\begin{proof}
Since $X(P)$ is contractible whenever $Z(P)$ is noncyclic,
we may assume that $Z(P)$ is cyclic. The dimension bound follows from Theorems~\ref{the3227c2p}--\ref{the64c4p}.

For even $n$, all noncontractible complexes are wedges of
equidimensional spheres. Both dimensions are attained by
cases (i) and (ii) of Theorem~\ref{the3227c2p}.

For odd $n$, cases (i), (iii) and (ii) of Theorem~\ref{the64c2p} give $a=0$, $b=0$ and $ab\neq0$, respectively.
\end{proof}

\noindent
{\bf{Disclosure statement}}

The authors have no conflicts of interest to disclose.

\noindent
{\bf{Tool Use}}

The authors used AI assistance to complete the language polishing, LaTeX typesetting, reference verification, format calibration, and verification of the main conclusions of the paper. In addition, the authors also used the GAP system to identify finite groups in the small group database. All tools are responsible for auxiliary tasks and did not participate in the derivation and proof of the main conclusions. The author assumes full responsibility for the mathematical results, proofs, references, and all other contents of this article.

\end{document}